\documentclass[reqno,a4paper, 11pt]{amsart}

\usepackage[a4paper=true,pdfpagelabels]{hyperref}
\usepackage{graphicx}

\usepackage[ansinew]{inputenc}
\usepackage{amsfonts,epsfig}
\usepackage{latexsym}
\usepackage{mathabx}
\usepackage{amsmath}
\usepackage{amssymb}

\usepackage{color}

\newtheorem{theorem}{Theorem}
\newtheorem{lemma}[theorem]{Lemma}
\newtheorem{corollary}[theorem]{Corollary}

\newtheorem{proposition}[theorem]{Proposition}

\theoremstyle{definition}

\theoremstyle{remark}

\numberwithin{equation}{section}

\newcommand{\D}{\mathbb{D}}
\newcommand{\DD}{\widehat{\mathcal{D}}}
\newcommand{\Dd}{\widecheck{\mathcal{D}}}
\newcommand{\M}{\mathcal{M}}
\newcommand{\DDD}{\mathcal{D}}

\newcommand{\N}{\mathbb{N}}
\newcommand{\R}{\mathbb{R}}

\newcommand{\C}{\mathbb{C}}

\renewcommand{\phi}{\varphi}

     \def\om{\omega}      
              
                  \def\z{\zeta}

\renewcommand{\H}{\mathcal{H}}

\begin{document}
\title[Two-weight Bergman projection and Littlewood-Paley estimates]{Moment characterizations for two-weight Bergman projection and Littlewood-Paley estimates}


\thanks{The authors are supported in part by Academy of Finland 356029.}

\makeatletter
\@namedef{subjclassname@2020}{\textup{2020} Mathematics Subject Classification}
\makeatother

\author[Jouni R\"atty\"a]{Jouni R\"atty\"a}
\address{Department of Physics and Mathematics\\
University of Eastern Finland\\
P.O.Box 111\\FI-80101 Joensuu\\
Finland}
\email{jouni.rattya@uef.fi}

\author[Siyu Wang]{Siyu Wang}
\address{Department of Physics and Mathematics\\
University of Eastern Finland\\
P.O.Box 111\\FI-80101 Joensuu\\
Finland}
\email{siyu.wang@uef.fi, siyuwang@fudan.edu.cn}

\maketitle
				
\begin{abstract}
We first establish a moment criterion for the boundedness of the Bergman projection $P_{\om}:L_{\nu}^{p}\to L_{\nu}^{p}$ for arbitrary radial weights $\om$ and $\nu$, thereby answering an analogue of Dostani\'{c}' question in the two-weight setting. Furthermore, we obtain a quantitative upper estimate for the norm of the Bergman projection with an optimal exponent.
Next, we identify a natural class of radial weights, defined in terms of their moments, that consists precisely of those weights for which the one-sided Littlewood-Paley formula for the weighted Bergman space $A_{\om}^{p}$,
  $$
  \|f\|_{A_{\om}^{p}}^{p}\lesssim\int_{\D}|f^{(k)}(z)|^{p}(1-|z|)^{kp}\om(z)\,dA(z)+\sum_{j=0}^{k-1}|f^{(j)}(0)|^{p},
  $$
holds for every analytic function $f$ on the unit disk $\D$ and for each fixed $0<p<\infty$ and $k\in\N$. This provides an affirmative answer to Conjecture~1 in [\emph{Bergman projection induced by radial weight, Adv. Math. 391 (2021), Paper No. 107950, 70 pp.}]. A key ingredient in our approach is a moment criterion for bounded embeddings between radially weighted Bergman spaces obtained herein.
\end{abstract}


\section{Introduction and main results}

For $0<p<\infty$, let $L_{\om}^{p}$ denote the weighted Lebesgue space consisting of all complex-valued measurable functions~$f$ on the unit disk~$\D=\{z\in\C:|z|<1\}$ for which
    $$
    \|f\|^{p}_{L_{\om}^{p}}=\int_{\D}|f(z)|^{p}\om(z)\,dA(z)<\infty,
    $$
where $dA(z)=\frac{dxdy}{\pi}$ is the normalized area measure on~$\D$ and $\om$ is a weight, that is, a non-negative and integrable function on~$\D$. Let $\mathcal{H}(\mathbb{D})$ denote the space of analytic functions on~$\mathbb{D}$, and define the weighted Bergman space by
    $
    A_{\om}^{p}=L_{\om}^{p}\cap \mathcal{H}(\D).
    $
For each radial weight $\om$, namely, a weight satisfying $\om(z)=\om(|z|)$ for all $z\in\D$, the norm convergence in~$A^p_\om$ implies the uniform convergence on compact subsets of~$\D$, and hence the point evaluation functionals are bounded on $A^p_\om$. Therefore $A_{\om}^{2}$ is a reproducing kernel Hilbert space with Bergman reproducing kernels~$B_{z}^{\om}$ satisfying
    $$
    f(z)
	=\langle f, B^\om_z\rangle_{A^2_\om}
	=\int_\D f(\z)\overline{B^\om_z(\z)}\om(\z)\,dA(\z),\quad z\in\D,\quad f\in A^2_\om.
    $$
This integral reproducing formula also holds for functions in $A^1_\om$. A standard calculation gives the series expansion
    $$
	B^\om_z(\z)
	=\frac12\sum_{n=0}^\infty\frac{\left(\overline{z}\z\right)^n}{\om_{2n+1}},\quad z,\zeta\in\D,
	$$
where
    $$
    \om_x=\int_0^1r^x\om(r)\,dr,\quad 1\le x<\infty,
    $$
denotes the $x$th moment of $\om$. The orthogonal Bergman projection from $L_{\om}^{2}$ to $A_{\om}^{2}$ is
    $$
    P_{\om}(f)(z)=\int_{\D}f(\z)\overline{B_{z}^{\om}(\z)}\om(\z)\,dA(\z),\quad z\in\D.
    $$
As usual, for the standard weight $\om(z)=(\alpha+1)(1-|z|^{2})^{\alpha}$ with $-1<\alpha<\infty$, we write $A_{\alpha}^{p}$ and~$P_{\alpha}$ for $A_{\om}^{p}$ and $P_{\om}$, respectively. The corresponding Bergman kernel admits the well-known explicit representation
    $$
    B^{\alpha}_z(\zeta)=\frac1{(1-\overline{z}\zeta)^{\alpha+2}},\quad z,\zeta\in\D.
    $$

In this paper, our main interest is to characterize the radial weights $\om$ and $\nu$ for which
    \begin{equation}\label{B-P-intro}
    \|P_{\om}(f)\|_{L_{\nu}^{p}}\lesssim\|f\|_{L_{\nu}^{p}},
    \quad f\in L_{\nu}^{p},
    \end{equation}
holds for fixed $1<p<\infty$. The study of the boundedness of the Bergman projection has attracted considerable interest over the past few decades, not only because of the mathematical challenges involved, but also because of its numerous applications in operator theory. For example, the Sarason conjecture for the Bergman space was disproved by exploiting its connection with a particular two-weight boundedness problem for the Bergman projection~\cite{APR1}. In the case of standard weights, a complete characterization of the weights $\nu$ for which $P_{\alpha}:L_{\nu}^{p}\to L_{\nu}^{p}$ is bounded was established in the pioneering work of Bekoll\'{e} and Bonami \cite{Be,BB}. This characterization was subsequently extended in \cite{DHWW,PRW} from standard weights to a certain class of radial doubling weights. Compared with the standard weight setting, the study of this doubling weight setting possesses additional challenges, arising in part from the lack of explicit formulas for the Bergman kernels $B_{z}^{\om}$ and the possible presence of their zeros. The approach in~\cite{PRW} relies on a specific kernel structure, while that in \cite{DHWW} builds upon an optimal off-diagonal pointwise upper estimate for the Bergman reproducing kernel recently established in \cite[Theorem~1]{PRWW}. Despite these developments, a complete characterization of the pairs of weights for which \eqref{B-P-intro} holds has remained open even in the radial setting. In 2004, Dostani\'{c}~\cite{Dos2004} formally posed the question for radial weights in the case $\om=\nu$ and subsequently showed that a necessary condition is a reverse H\"{o}lder's condition \cite{Dos2009}. In 2021, Pel\'aez and the first author~\cite{PelRat2021} proved that the Bergman projection $P_{\om}:L_{\om}^{p}\to L_{\om}^{p}$ is bounded when $\om$ belongs to the radial doubling class~$\widehat{\DDD}$, the definition of which is given a bit later, and conjectured that for each fixed $p\in(1,\infty)\setminus\{2\}$, this class consists precisely of those radial weights for which $P_{\om}$ is bounded on~$L_{\om}^{p}$. Recently, Li and Wang~\cite{LW} gave an affirmative answer to this conjecture by showing that Dostani\'{c}' reverse H\"{o}lder's condition implies $\widehat{\DDD}$, and thereby settling Dostani\'{c}' 2004-question. Pel\'aez and the first author~\cite{PR2016/1} studied the two-weight problem formulated in \eqref{B-P-intro} when both $\om$ and~$\nu$ belong to the class of regular weights, a smooth subclass of $\widehat{\DDD}$. This result was later extended to more general doubling weights \cite{MOPR2023,PelRosaRat2024,PelRat2021}.

Now we state our first main result as follows, providing a complete characterization of the radial weights $\om$ and $\nu$ satisfying \eqref{B-P-intro}. Here $p'$ denotes the conjugate exponent of $p\in(1,\infty)$ such that $\frac{1}{p}+\frac{1}{p'}=1$.

\begin{theorem}\label{B-P}
Let $\om,\nu$ be radial weights and $1<p<\infty$. Further, let $\sigma=\sigma_{\om,\nu,p}=(\om\nu^{-\frac{1}{p}})^{p'}$. Then the Bergman projection $P_{\om}: L_{\nu}^{p}\to L_{\nu}^{p}$ is bounded if and only if
  \begin{equation}\label{B-P-eq1-moment}
  D_{p}(\om,\nu)=\sup_{n\in\N\cup\{0\}}\frac{\nu_{np+1}^{\frac{1}{p}}\sigma_{np'+1}^{\frac{1}{p'}}}{\om_{2n+1}}<\infty.
  \end{equation}
\end{theorem}

Pel\'aez et al. have proved that $D_{p}(\om,\nu)\le \|P_{\om}\|_{L_{\nu}^{p}\to L_{\nu}^{p}}$~\cite{PelRosaRat2024}, investigated the converse direction for some radial doubling setting \cite{MOPR2023,PelRosaRat2024}, and left open whether $D_{p}(\om,\nu)<\infty$ is also sufficient for $P_{\om}:L_{\nu}^{p}\to L_{\nu}^{p}$ to be bounded for any pair $(\om,\nu)$ of radial weights. Theorem~\ref{B-P} shows that this condition is indeed sufficient for the boundedness of~$P_{\om}$. Our approach to Theorem~\ref{B-P} is simple and direct, although a bit technical. It allows us to treat the more general two-weight setting and differs substantially from the method employed in \cite{LW} for the one-weight case, where the Bergman projection is viewed as a Calder\'{o}n-Zygmund operator and the proof relies on the pointwise kernel estimates. The well-known connection between the boundedness of the Bergman projection and the duality of Bergman spaces states that the Bergman projection $P_{\om}: L_{\nu}^{p}\to L_{\nu}^{p}$ is bounded if and only if the dual space of~$A_{\nu}^{p}$ can be identified with $A_{\sigma}^{p'}$ via the $A_{\om}^{2}$-pairing, with equivalence of norms. Therefore a further consequence of Theorem~\ref{B-P} is a complete characterization of the corresponding duality relation in terms of the moment condition \eqref{B-P-eq1-moment}.

We prove the sufficiency of the moment condition \eqref{B-P-eq1-moment} for the boundedness of the Bergman projection by showing that
   \begin{equation}\label{B-P-eq1}
   \|P_{\om}\|_{L_{\nu}^{p}\to L_{\nu}^{p}}\lesssim D^{\max\{p,p'\}}_{p}(\om,\nu).
   \end{equation}
However, in the Hilbert space case, one readily sees that $\|P_{\om}\|_{L_{\nu}^{2}\to L_{\nu}^{2}}= D_{2}(\om,\nu)$, which reveals that the exponent $\max\{p,p'\}$ in the upper estimate in \eqref{B-P-eq1} is not sharp. This observation naturally leads us to seek the optimal exponent for $1<p<\infty$. Our following theorem settles this question by establishing the sharp exponent $\frac{\max\{p,p'\}}{2}$.

\begin{theorem}\label{B-P-sharp}
Let $\om,\nu$ be radial weights and $1<p<\infty$. Then there exists a constant $C=C(p,\om)>0$ such that
   \begin{equation}\label{B-P-eq1-sharp}
   \|P_{\om}\|_{L_{\nu}^{p}\to L_{\nu}^{p}}\le C D^{\frac{\max\{p,p'\}}{2}}_{p}(\om,\nu).
   \end{equation}
Moreover, the exponent $\frac{\max\{p,p'\}}{2}$ in the upper bound is optimal for each fixed $1<p<\infty$.
\end{theorem}

As will be seen in the proof, the constant $C$ in \eqref{B-P-eq1-sharp} can be taken to be
    $$
    C=C(p)\left(\frac{\om_{1}}{\om_{3}}\right)^{\frac{\max\{p,p'\}}{2}},
    $$
since the dependence on $\om$ arises only when passing from the supremum of the quotient in \eqref{B-P-eq1-moment} over all non-negative real numbers to that over all non-negative integers.

The reason we state Theorems~\ref{B-P} and~\ref{B-P-sharp} and later prove them in separate sections is to distinguish the tools sufficient for establishing the qualitative characterization from the further technical machinery required to obtain the optimal exponent in the quantitative one. While building on all the preparatory results and basic tools used to establish \eqref{B-P-eq1}, the proof of the latter theorem is considerably more delicate and relies on additional tools from harmonic analysis, including the classical Littlewood-Paley theorem and the Rubio de Francia's inequality. The key feature of our approach here is a refined structure involving both weights $\om$ and~$\nu$, whereas the decomposition used in the proof of \eqref{B-P-eq1} depends only on $\om$. This structure, combined with a dyadic summation procedure and several auxiliary results, in particular, the local mass estimate and the grouped summation estimate, enables us to pass from local to global estimates while preserving the optimal exponent.

As mentioned above, for each fixed $p\in(1,\infty)\setminus\{2\}$, the class $\widehat{\DDD}$ consists precisely of those radial weights $\om$ such that the Bergman projection $P_{\om}:L_{\om}^{p}\to L_{\om}^{p}$ is bounded. Beyond this characterization, this class of weights plays a central role in the theory of weighted Bergman spaces, arising naturally in a variety of fundamental problems. In particular, $\widehat{\DDD}$ has been shown to be the largest class of radial weights for which a certain optimal off-diagonal pointwise upper estimate for the Bergman reproducing kernel holds, the one-sided Littlewood-Paley estimate is valid, and the Bergman projection $P_{\om}:L^{\infty}\to\mathcal{B}$ is bounded in this endpoint case \cite{PelRat2021,PRWW}. Recall that a radial weight $\om\in\DD$ if it satisfies the moment condition $\om_{n}\lesssim\om_{2n}$ for all $n\in\N$. It is also known that $\DD$ can be characterized by the doubling condition $\widehat{\om}(r)\lesssim\widehat{\om}(\frac{1+r}{2})$ for all $0\le r<1$ \cite{PelSum14}, where $\widehat{\om}(r)=\int_{r}^{1}\om(s)s\,ds$ and we assume throughout that $\widehat{\om}$ is strictly positive on $\D$, since otherwise $A_{\om}^{p}=\mathcal{H}(\mathbb{D})$. Besides $\DD$, several other classes of radial doubling weights emerge from the study of weighted Bergman spaces and admit intrinsic characterizations. We say
$\om\in\Dd$ if there exist constants $K=K(\om)>1$ and~$C=C(\om)>1$ such that the reverse doubling condition $\widehat{\om}(r)\ge C\widehat{\om}\left(1-\frac{1-r}{K}\right)$ holds for all~$0\le r<1$. A radial weight $\om\in\M$ if there exist~$C=C(\om)>1$ and $K=K(\om)>1$ such that~$\om_{n}\ge C\om_{Kn}$ for all~$n\in\N$. For $x\in\R$, denote $\om_{[x]}=\om(1-|\cdot|)^{x}$. A useful characterization of $\mathcal{M}$ was established in \cite[(1.2)]{PelRat2021}, showing that $\om\in\mathcal{M}$ if and only if, for some (equivalently for each) $\beta>0$, there exists a constant $C=C(\om,\beta)>0$ such that
   \begin{equation}\label{property-M}
   \om_{x}\le C x^{\beta}\left(\om_{[\beta]}\right)_{x},\quad 1\le x<\infty.
   \end{equation}
It was further shown in \cite[Theorem~2]{PelRat2021} that $\om\in\mathcal{M}$ if and only if the Bloch space $\mathcal{B}$ is continuously embedded into $P_{\om}(L^{\infty})$. The relationship between these classes was clarified in \cite[Theorem~3~and~Proposition~14]{PelRat2021}, where it was proved that~$\Dd$ is a proper subset of $\M$, although $\DD\cap\M=\DD\cap\Dd$, with the common intersection denoted by $\DDD$.

We now turn to Littlewood-Paley estimates, which constitute a fundamental analytical tool and are closely related to the boundedness of the Bergman projection, as illustrated in \cite{AC,PR2016/1,PelRat2021,zhu2007}. It was established in \cite[Theorem~5]{PelRat2021} that the class $\DDD$ is exactly the class of radial weights $\om$ for which the Littlewood-Paley formula
  \begin{equation}\label{L-P-Reverse-eq1-intro}
  \|f\|_{A_{\om}^{p}}^{p}\asymp\int_{\D}|f^{(k)}(z)|^{p}(1-|z|)^{kp}\om(z)\,dA(z)+\sum_{j=0}^{k-1}|f^{(j)}(0)|^{p},
  \quad f\in\mathcal{H}(\D),
  \end{equation}
is valid. Moreover, the inequality ``$\gtrsim$" holds if and only if $\om\in\widehat{\DDD}$. It was also shown that the reverse inequality ``$\lesssim$" holds if and only if $\om\in\mathcal{M}$ when $p$ is an even integer, and it was conjectured that this characterization remains valid for all $0<p<\infty$ \cite[Theorem~6,~Proposition~27~and~Conjecture~1]{PelRat2021}. Our next main result confirms this conjecture in its full generality.

\begin{theorem}\label{L-P-Reverse}
Let $\om$ be a radial weight, $0<p<\infty$ and $k\in\N$. Then there exists a constant $C=C(\om,p,k)>0$ such that
  \begin{equation}\label{L-P-Reverse-eq1}
  \|f\|_{A_{\om}^{p}}^{p}\le C\left(\int_{\D}|f^{(k)}(z)|^{p}(1-|z|)^{kp}\om(z)\,dA(z)+\sum_{j=0}^{k-1}|f^{(j)}(0)|^{p}\right),
  \quad f\in\mathcal{H}(\D),
  \end{equation}
if and only if $\om\in\mathcal{M}$.
\end{theorem}

Our approach to Theorem~\ref{L-P-Reverse} is based on a moment criterion for the boundedness of the embedding $I: A^{p}_{\om}\to A_{\nu}^{p}$ when $0<p<\infty$ and $\om,\nu$ are arbitrary radial weights. A crucial tool is a characterization of certain positive radial functions in terms of analytic functions on~$\D$. Abakumov and Doubtsov \cite[Theorem~1.2]{AbaDou2015} proved that, for a non-decreasing, continuous, unbounded function $w:[0,1)\to (0,\infty)$, there exist $f_{1},f_{2}\in\H(\D)$ such that $|f_{1}(z)|+|f_{2}(z)|\asymp w(|z|)$ for all $z\in\D$ if and only if $w$ is comparable to a logarithmically convex function. For earlier results in this direction, see \cite{AbaDou2012,GroPelRat2014,KwonPav2011,RU1991}. Building on this result, Doubtsov \cite[Theorem~1.1]{Dou2018} provided a counterpart via integral means, demonstrating that for every non-decreasing, continuous and logarithmically convex function $w:[0,1)\to (0,\infty)$, there exists a single function $f\in\H(\D)$ whose integral mean $M_{p}(r,f)=(\frac{1}{2\pi}\int_{0}^{2\pi}|f(re^{i\theta})|^{p}\,d\theta)^{\frac{1}{p}}$ is comparable to $w(r)$ for all $0\le r<1$ and for each fixed $0<p<\infty$. This latter result will be used in our study of embeddings between radially weighted Bergman spaces.

In this paper, we use $C=C(\cdot)$ to denote a positive constant whose value depends only on the parameters indicated in parentheses, and may vary from one instance to another. The notation $a\lesssim b$ or $b\gtrsim a$ means that there exists a constant~$C$ such that $a\le Cb$. We write $a\asymp b$ if $a\lesssim b\lesssim a$, and we say that $a$ and $b$ are comparable.

\section{Proof of Theorem~\ref{B-P}}\label{S-B-P}

We begin with some estimates for the moments of radial weights.

\begin{lemma}\label{moment-property}
Let $\om$ be a radial weight and $1<C<\infty$. Then there exists a sequence $\{t_{j}\}_{j=0}^{\infty}$, depending only on $\om$ and $C$, satisfying $0=t_{0}<t_{1}<t_{2}<\cdots$ and $t_{j}\to\infty$ such that
    \begin{equation}\label{moment-property-eq1}
    C\om_{t_{j}+t_{j+1}+1}^{2}=\om_{2t_{j}+1}\om_{2t_{j+1}+1},\quad j\in\N\cup\{0\},
    \end{equation}
and
    \begin{equation}\label{moment-property-eq2}
    \frac{c^{t}}{\om_{2t+1}}\le C\max\left\{\frac{c^{t_{j}}}{\om_{2t_{j}+1}},\frac{c^{t_{j+1}}}{\om_{2t_{j+1}+1}}\right\},
    \quad 0<c<1,\quad t_{j}\le t\le t_{j+1}, \quad j\in\N\cup\{0\}.
    \end{equation}
\end{lemma}
\begin{proof} Let
       $$
       q_{\om}(x,y)=\frac{\om_{x+y+1}^{2}}{\om_{2x+1}\om_{2y+1}},
       \quad x,y\ge0.
       $$
For $x\ge 0$, consider the probability measure on $[0,1)$, defined by
      $$
      dW_{\om,x}(r)=\frac{\om(r)r^{2x+1}\,dr}{\om_{2x+1}},\quad 0\le r<1.
      $$
By Cauchy-Schwarz's inequality, we have
      \begin{equation*}
      \begin{split}
      q_{\om}(x,y)
      &\lesssim W_{\om,x}([0,r))W_{\om,y}([0,r))+W_{\om,x}([r,1))W_{\om,y}([r,1))\\
      &\le W_{\om,x}([0,r))+W_{\om,y}([r,1)),\quad x,y\ge0,\quad 0\le r<1,
      \end{split}
      \end{equation*}
where, for $ 0<r<R<1$,
     $$
     W_{\om,x}([0,r))\le\frac{\om_{1}r^{2x}}{\widehat{\om}(R)R^{2x}}\to 0, \quad x\to \infty.
     $$
This together with $\lim_{r\to 1^{-}}W_{\om,y}([r,1))=0$ yields that $\lim_{x\to\infty} q_{\om}(x,y)=0$ for each fixed $y\ge0$. Since $q_{\om}(y,y)=1$ and the map $x\mapsto q_{\om}(x,y)$ is continuous for each fixed $y\ge0$, by the intermediate value theorem, it follows that there exists an $x=x(\om,C,y)$ such that $x>y$ and $Cq_{\om}(x,y)=1$. Hence we may recursively choose $0=t_{0}<t_{1}<t_{2}<\cdots$ such that \eqref{moment-property-eq1} is valid. Moreover, $t_{j}\to\infty$ as $j\to\infty$. For otherwise, continuity would imply $C=1$, which contradicts $C>1$.

We now prove \eqref{moment-property-eq2}. For each $j\in\N\cup\{0\}$ and $t\in[t_{j},t_{j+1}]$, we may write $t=(1-\alpha)t_{j}+\alpha t_{j+1}$ for some $\alpha=\alpha(t,j)\in[0,1]$. For $\alpha\in [0,\frac{1}{2})$, the identity $t_{j}+t_{j+1}+1=\frac{2t+1}{2(1-\alpha)}+\frac{1-2\alpha}{2(1-\alpha)}(2t_{j+1}+1)$ together with H\"{o}lder's inequality shows that
       $$
       \om_{t_{j}+t_{j+1}+1}\le \om_{2t+1}^{\frac{1}{2(1-\alpha)}}\om_{2t_{j+1}+1}^{\frac{1-2\alpha}{2(1-\alpha)}}.
       $$
Observe that this inequality holds trivially for $\alpha=\frac{1}{2}$. Hence, by \eqref{moment-property-eq1}, we deduce
       \begin{equation}\label{moment-property-eq3}
      \om_{2t_{j}+1}^{1-\alpha}\om_{2t_{j+1}+1}^{\alpha}\le  C^{1-\alpha}\om_{2t+1}.
       \end{equation}
For $\alpha\in (\frac{1}{2},1]$, a similar calculation gives
       \begin{equation}\label{moment-property-eq4}
       \om_{2t_{j}+1}^{1-\alpha}\om_{2t_{j+1}+1}^{\alpha}\le C^{\alpha}\om_{2t+1}.
       \end{equation}
By \eqref{moment-property-eq3} and \eqref{moment-property-eq4}, we obtain
       \begin{equation*}
       \om_{2t_{j}+1}^{1-\alpha}\om_{2t_{j+1}+1}^{\alpha}\le C\om_{2t+1},
       \end{equation*}
for all $\alpha\in[0,1]$. Thus we have
     $$
     \frac{c^{t}}{\om_{2t+1}}
     \le C\left(\frac{c^{t_{j}}}{\om_{2t_{j}+1}}\right)^{1-\alpha}\left(\frac{c^{t_{j+1}}}{\om_{2t_{j+1}+1}}\right)^{\alpha}
     \le C\max\left\{\frac{c^{t_{j}}}{\om_{2t_{j}+1}},\frac{c^{t_{j+1}}}{\om_{2t_{j+1}+1}}\right\},
     \quad 0<c<1,
     $$
which yields \eqref{moment-property-eq2}, and therefore we finish the proof.
\end{proof}

\medskip

Fix $C=16$ in  Lemma~\ref{moment-property}, and construct the corresponding sequence $\{t_{j}\}_{j=0}^{\infty}$. Now we split the interval $[0,1)$ into pieces. Define
     $$
     r_{j}=\left(\frac{\om_{2t_{j+1}+1}}{\om_{2t_{j}+1}}\right)^{\frac{1}{2(t_{j+1}-t_{j})}},\quad j\in\N\cup\{0\}.
     $$
Throughout the paper, $\{t_{j}\}_{j=0}^{\infty}$ and $\{r_{j}\}_{j=0}^{\infty}$ will always denote the sequences defined here.
Observe that $t\mapsto \log\om_{2t+1}$ is convex, and therefore $0<r_{0}\le r_{1}\le r_{2}\le\cdots<1$. Write $r_{-1}=0$. We next show that
    \begin{equation}\label{property-split-eq1}
    \int_{r_{j-1}}^{r_{j}}\om(r)r^{2t_{j}+1}\,dr\ge\frac{1}{2}\om_{2t_{j}+1},\quad j\in\N\cup\{0\}.
    \end{equation}
Since $\frac{r^{t_{j}}}{\sqrt{\om_{2t_{j}+1}}}\le \frac{r^{t_{j-1}}}{\sqrt{\om_{2t_{j-1}+1}}}$ when $r\in(0,r_{j-1}]$ for all $j\in\N$ and $\frac{r^{t_{j}}}{\sqrt{\om_{2t_{j}+1}}}\le \frac{r^{t_{j+1}}}{\sqrt{\om_{2t_{j+1}+1}}}$ when $r\in[r_{j},1)$ for all $j\in\N\cup\{0\}$, by the identity \eqref{moment-property-eq1}, we deduce
    \begin{equation*}\label{property-split-eq2}
    \begin{split}
    &\frac{1}{\om_{2t_{j}+1}}\int_{r_{j-1}}^{r_{j}}\om(r)r^{2t_{j}+1}\,dr= 1-\frac{1}{\om_{2t_{j}+1}}\int_{0}^{r_{j-1}}\om(r)r^{2t_{j}+1}\,dr-\frac{1}{\om_{2t_{j}+1}}\int_{r_{j}}^{1}\om(r)r^{2t_{j}+1}\,dr\\
    &\quad\ge1-\frac{1}{\sqrt{\om_{2t_{j}+1}\om_{2t_{j-1}+1}}}
    \int_{0}^{r_{j-1}}\om(r)r^{t_{j}+t_{j-1}+1}\,dr
    -\frac{1}{\sqrt{\om_{2t_{j}+1}\om_{2t_{j+1}+1}}}\int_{r_{j}}^{1}\om(r)r^{t_{j}+t_{j+1}+1}\,dr\\
    &\quad\ge 1-\frac{1}{4}-\frac{1}{4}=\frac{1}{2},
    \quad j\in\N,
    \end{split}
    \end{equation*}
and
    \begin{equation*}\label{property-split-eq3}
    \frac{1}{\om_{2t_{0}+1}}\int_{0}^{r_{0}}\om(r)r^{2t_{0}+1}\,dr
    \ge1-\frac{1}{\sqrt{\om_{2t_{0}+1}\om_{2t_{1}+1}}}\int_{r_{0}}^{1}\om(r)r^{t_{0}+t_{1}+1}\,dr\ge\frac{3}{4}.
    \end{equation*}
Hence \eqref{property-split-eq1} is proved. Furthermore, $0<r_{0}<r_{1}< r_{2}<\cdots<1$, and also $r_{j}\to 1^-$ as $j\to \infty$. For otherwise, assume $R=\lim_{j\to\infty}r_{j}<1$. Then
   $$
   \frac{\int_{0}^{R}\om(r)r^{2t_{j}+1}\,dr}{\om_{2t_{j}+1}}
   \le \frac{\om_{1}R^{2t_{j}}}{\widehat{\om}(R')R'^{2t_{j}}}\to 0, \quad j\to\infty,\quad 0<R<R'<1,
   $$
which contradicts \eqref{property-split-eq1}. Thus the sequence $\{r_{j}\}_{j=-1}^{\infty}$ induces a partition of $[0,1)$ such that $[0,1)=\cup_{j=-1}^{\infty}[r_{j},r_{j+1})$.

\medskip

\begin{lemma}\label{lemma-local-estimate}
Let $1<p<\infty$ and $\om$ be a radial weight, and let
      \begin{equation}\label{W-def}
      W_{\om,p,j,k}=\frac{1}{\om_{pt_{j}+1}}\int_{r_{k-1}}^{r_{k}}\om(r)r^{pt_{j}+1}\,dr,\quad j,k\in\N\cup\{0\}.
      \end{equation}
Then there exists a constant $C=C(p)>0$ such that, for every sequence $\{a_{k}\}_{k=0}^{\infty}$ with $a_{0},a_{1},\ldots\ge0$,
    \begin{equation}\label{quote later}
    \sum_{j=0}^{\infty}W_{\om,p,j,j}\left(\sum_{k=0}^{\infty}W_{\om,p,j,k}^{\frac{1}{p}}a_{k}\right)^{p'}
    \le C\left(\sum_{k=0}^{\infty}a_{k}^{p'}\right).
    \end{equation}
\end{lemma}
\begin{proof}
Since $r^{pt_{j}}s^{pt_{l}}\ge r^{pt_{l}}s^{pt_{j}}$ when $0\le s\le r<1$ and $j\ge l$, multiplying both sides by $\frac{\om(r)r\om(s)s}{\om_{pt_{j}+1}\om_{pt_{l}+1}}$, and integrating with respect to $r$ over $[r_{l-1},r_{l}]$ and with respect to $s$ over $[0,r_{l-1}]$, we obtain
     $$
     W_{\om,p,j,l}\left(\int_{0}^{r_{l-1}}\frac{\om(s)s^{pt_{l}+1}}{\om_{pt_{l}+1}}ds\right)
     \ge W_{\om,p,l,l}\left(\int_{0}^{r_{l-1}}\frac{\om(s)s^{pt_{j}+1}}{\om_{pt_{j}+1}}ds\right),
     \quad l\le j.
     $$
Adding $W_{\om,p,j,l}W_{\om,p,l,l}$ to both sides of the preceding inequality yields
    $$
    W_{\om,p,j,l}\ge
    W_{\om,p,j,l}\left(\int_{0}^{r_{l}}\frac{\om(s)s^{pt_{l}+1}}{\om_{pt_{l}+1}}ds\right)
    \ge W_{\om,p,l,l}\left(\int_{0}^{r_{l}}\frac{\om(s)s^{pt_{j}+1}}{\om_{pt_{j}+1}}ds\right),
     \quad l\le j.
    $$
Hence
    $$
    \int_{0}^{r_{l-1}}\frac{\om(s)s^{pt_{j}+1}}{\om_{pt_{j}+1}}ds
    =\int_{0}^{r_{l}}\frac{\om(s)s^{pt_{j}+1}}{\om_{pt_{j}+1}}ds- W_{\om,p,j,l}
    \le \left(1-W_{\om,p,l,l}\right)\left(\int_{0}^{r_{l}}\frac{\om(s)s^{pt_{j}+1}}{\om_{pt_{j}+1}}ds\right),
    \quad l\le j.
    $$
By iteration, we have
   \begin{equation}\label{newlemma-eq1}
   \begin{split}
   &\sum_{i=0}^{k}W_{\om,p,j,i}
   =\int_{0}^{r_{k}}\frac{\om(s)s^{pt_{j}+1}}{\om_{pt_{j}+1}}ds
   \le\prod_{l=k+1}^{j}\left(1-W_{\om,p,l,l}\right)\left(\int_{0}^{r_{j}}\frac{\om(s)s^{pt_{j}+1}}{\om_{pt_{j}+1}}ds\right)\\
   &\quad\le\prod_{l=k+1}^{j}\left(1-W_{\om,p,l,l}\right)
   \le\prod_{l=k+1}^{j} e^{-W_{\om,p,l,l}}=e^{-(S_{j}-S_{k})},
   \quad k<j,
   \end{split}
   \end{equation}
where $S_{j}=\sum_{l=0}^{j}W_{\om,p,l,l}$ for $j\in\N\cup\{0\}$ and $S_{-1}=0$.
A similar argument shows that
   \begin{equation}\label{newlemma-eq2}
   \sum_{i=k}^{\infty}W_{\om,p,j,i}
   \le\prod_{l=j}^{k-1}\left(1-W_{\om,p,l,l}\right)
   \le \prod_{l=j}^{k-1} e^{-W_{\om,p,l,l}}=e^{-(S_{k-1}-S_{j-1})}
   \le e^{1-(S_{k}-S_{j})},
   \quad k>j.
   \end{equation}
For each fixed $j\in\N\cup\{0\}$ and $0<t<\infty$, let $k_{1}=\max\{k\in\N\cup\{0\}:S_{k}\le S_{j}-t\}$ and $k_{2}=\min\{k\in\N\cup\{0\}:S_{k}\ge S_{j}+t\}$ whenever the sets are non-empty. The corresponding terms are taken to be zero if either set is empty. It follows from \eqref{newlemma-eq1} and \eqref{newlemma-eq2} that
    \begin{equation}\label{newlemma-eq3}
    \begin{split}
    \sum_{\{k:|S_{k}-S_{j}|\ge t\}}W_{\om,p,j,k}
    &=\sum_{k=0}^{k_{1}}W_{\om,p,j,k}+\sum_{k=k_{2}}^{\infty}W_{\om,p,j,k}\\
    &\le e^{-(S_{j}-S_{k_{1}})}+e^{1-(S_{k_{2}}-S_{j})}
    \le (1+e)e^{-t}.
    \end{split}
    \end{equation}
With these preparations, we can start proving \eqref{quote later}. H\"{o}lder's inequality yields
    $$
    \left(\sum_{k=0}^{\infty}W_{\om,p,j,k}^{\frac{1}{p}}a_{k}\right)^{p'}
    \le \left(\sum_{k=0}^{\infty}W_{\om,p,j,k}e^{\frac{|S_{k}-S_{j}|}{2}}\right)^{\frac{p'}{p}}
    \left(\sum_{k=0}^{\infty}a_{k}^{p'}e^{-\frac{|S_{k}-S_{j}|p'}{2p}}\right),
    \quad j\in\N\cup\{0\},
    $$
where, by Fubini's theorem and \eqref{newlemma-eq3},
   \begin{equation*}
   \begin{split}
   & \sum_{k=0}^{\infty}W_{\om,p,j,k}e^{\frac{|S_{k}-S_{j}|}{2}}
    =\sum_{k=0}^{\infty}W_{\om,p,j,k}+\frac{1}{2}\sum_{k=0}^{\infty}W_{\om,p,j,k}\int_{0}^{|S_{k}-S_{j}|}e^{\frac{t}{2}}\,dt\\
   &\quad =1+\frac{1}{2}\int_{0}^{\infty}e^{\frac{t}{2}}\left(\sum_{\{k:|S_{k}-S_{j}|\ge t\}}W_{\om,p,j,k}\right)\,dt
   \le 2+e,\quad j\in\N\cup\{0\}.
   \end{split}
   \end{equation*}
Therefore
   \begin{equation*}
   \begin{split}
   &\sum_{j=0}^{\infty}W_{\om,p,j,j}\left(\sum_{k=0}^{\infty}W_{\om,p,j,k}^{\frac{1}{p}}a_{k}\right)^{p'}
   \le (2+e)^{\frac{p'}{p}}\sum_{j=0}^{\infty}W_{\om,p,j,j} \left(\sum_{k=0}^{\infty}a_{k}^{p'}e^{-\frac{|S_{k}-S_{j}|p'}{2p}}\right)\\
   &\quad =(2+e)^{\frac{p'}{p}}\sum_{k=0}^{\infty}a_{k}^{p'}
   \left(\sum_{j=0}^{\infty}W_{\om,p,j,j} e^{-\frac{|S_{k}-S_{j}|p'}{2p}}\right),
   \end{split}
   \end{equation*}
where
   \begin{equation*}
   \begin{split}
   &\sum_{j=0}^{\infty}W_{\om,p,j,j} e^{-\frac{|S_{k}-S_{j}|p'}{2p}}
   =\sum_{j=0}^{\infty}(S_{j}-S_{j-1})e^{-\frac{|S_{k}-S_{j}|p'}{2p}}
   \le e^{\frac{p'}{2p}}\sum_{j=0}^{\infty}\int_{S_{j-1}}^{S_{j}}e^{-\frac{|S_{k}-x|p'}{2p}}\,dx\\
   &\quad \le e^{\frac{p'}{2p}}\int_{0}^{\infty}e^{-\frac{|S_{k}-x|p'}{2p}}\,dx\le \frac{4pe^{\frac{p'}{2p}}}{p'}.
   \end{split}
   \end{equation*}
Thus
   $$
   \sum_{j=0}^{\infty}W_{\om,p,j,j}\left(\sum_{k=0}^{\infty}W_{\om,p,j,k}^{\frac{1}{p}}a_{k}\right)^{p'}
   \le\frac{4pe^{\frac{p'}{2p}}(2+e)^{\frac{p'}{p}}}{p'}\sum_{k=0}^{\infty}a_{k}^{p'},
   $$
and we finish the proof.
\end{proof}

\medskip
Now we are ready to prove Theorem~\ref{B-P}.
\medskip

\noindent\emph{Proof of Theorem~\ref{B-P}}. Assume $D_{p}(\om,\nu)<\infty$. Observe that $\sigma$ is a weight on $\D$ since $\sigma_{1}\le D_{p}^{p'}(\om,\nu)\om_{1}^{p'}\nu_{1}^{-\frac{p'}{p}}$. Hence, the inclusion $L_{\nu}^{p}\subset L_{\om}^{1}$ holds by H\"{o}lder's inequality. For each fixed $N\in\N\cup\{0\}$, define the truncated Bergman projection by
      $$
      P_{\om}^{N}(f)(z)=\int_{\D}f(\z)\left(\sum_{n=0}^{N}\frac{(\overline{\z}z)^{n}}{2\om_{2n+1}}\right)\om(\z)\,dA(\z),
      \quad f\in L_{\nu}^{p},\quad z\in\D.
      $$
Then
    \begin{equation}\label{proof-B-P-eq9}
    P_{\om}^{N}(f)(z)
    =\int_{0}^{1}\left(\sum_{n=0}^{N}\frac{(rs)^{n}}{\om_{2n+1}}\widehat{f_{s}}(n)e^{in\theta}\right)\om(s)s\,ds,
    \quad z=re^{i\theta}\in\D,
    \end{equation}
where $f_{s}(z)=f(sz)$ for $z\in\overline{\D}$ and $s\in[0,1)$, a notation we use throughout, and $\widehat{f_{s}}(n)=\frac{1}{2\pi}\int_{0}^{2\pi}f_{s}(e^{it})e^{-int}\,dt$ denotes the $n$-th Fourier coefficient of $f_{s}$.
By the classical M.~Riesz theorem (see \cite{Hoff1988} for example), we deduce that there exists a constant $C_{1}=C_{1}(p)>0$ such that
    \begin{equation}\label{proof-B-P-eq2}
    \left\|\sum_{n=0}^{N}\widehat{f_{s}}(n)e^{in\theta}\right\|_{L^{p}[0,2\pi]}
    \le C_{1}\|f_{s}\|_{L^{p}[0,2\pi]},\quad N\in\N\cup\{0\},
    \end{equation}
where, throughout the paper, $\|h\|^{p}_{L^{p}[0,2\pi]}=\int_{0}^{2\pi}|h(e^{i\theta})|^{p}\,d\theta$. Applying Abel's summation formula yields
   \begin{equation}\label{proof-B-P-eq10}
   \sum_{n=0}^{N}a_{n}\widehat{f_{s}}(n)e^{in\theta}
   =a_{N}\sum_{n=0}^{N}\widehat{f_{s}}(n)e^{in\theta}
   +\sum_{n=0}^{N-1}(a_{n}-a_{n+1})\left(\sum_{k=0}^{n}\widehat{f_{s}}(k)e^{ik\theta}\right),
   \quad a_{n}\in\mathbb{C}.
  \end{equation}
Take $a_{n}=\frac{(rs)^{n}}{\om_{2n+1}}$. It then follows from \eqref{proof-B-P-eq10}, \eqref{proof-B-P-eq2} and the inequality
        \begin{equation}\label{proof-B-P-eq6add-new}
        |a_{N}|+\sum_{n=0}^{N-1}|a_{n}-a_{n+1}|\le 2\max_{0\le n\le N}|a_{n}|
        \end{equation}
that
    \begin{equation}\label{proof-B-P-eq6}
    \left\|\sum_{n=0}^{N}\frac{(rs)^{n}}{\om_{2n+1}}\widehat{f_{s}}(n)e^{in\theta}\right\|_{L^{p}[0,2\pi]}
    \le 2C_{1}\left(\max_{0\le n\le N}\frac{(rs)^{n}}{\om_{2n+1}}\right)\|f_{s}\|_{L^{p}[0,2\pi]}.
    \end{equation}
Observe that there exists a non-negative integer $j(N)$ such that $t_{j(N)}\le N<t_{j(N)+1}$, and for each integer $n$ satisfying $0\le n\le N$, there exists an integer $j(n)$ such that $0\le j(n)\le j(N)$ and $t_{j(n)}\le n<t_{j(n)+1}$. Hence, by \eqref{proof-B-P-eq9}, Minkowski's inequality, \eqref{proof-B-P-eq6} and \eqref{moment-property-eq2}, we obtain
    \begin{equation}\label{proof-B-P-eq15}
    \begin{split}
    M_{p}(r,P_{\om}^{N}(f))
    &=\left(\frac{1}{2\pi}\int_{0}^{2\pi}\left|\int_{0}^{1}
    \left(\sum_{n=0}^{N}\frac{(rs)^{n}}{\om_{2n+1}}\widehat{f_{s}}(n)e^{in\theta}\right)\om(s)s\,ds\right|^{p}
    \,d\theta\right)^{\frac{1}{p}}\\
    &\le\frac{1}{(2\pi)^{\frac{1}{p}}}\int_{0}^{1}\left(\int_{0}^{2\pi} \left|\sum_{n=0}^{N}\frac{(rs)^{n}}{\om_{2n+1}}\widehat{f_{s}}(n)e^{in\theta}\right|^{p}\,d\theta\right)^{\frac{1}{p}}\om(s)s\,ds\\
    &\le\frac{2C_{1}}{(2\pi)^{\frac{1}{p}}}\int_{0}^{1}
    \left(\max_{0\le n\le N}\frac{(rs)^{n}}{\om_{2n+1}}\right)\|f_{s}\|_{L^{p}[0,2\pi]}\om(s)s\,ds\\
    &\le\frac{32C_{1}}{(2\pi)^{\frac{1}{p}}}
    \left(\sum_{n=0}^{j(N)+1}\frac{r^{t_{n}}}{\om_{2t_{n}+1}}
    \int_{0}^{1}\|f_{s}\|_{L^{p}[0,2\pi]}\om(s)s^{t_{n}+1}\,ds\right),
    \quad 0\le r<1,
    \end{split}
    \end{equation}
where, by H\"{o}lder's inequality,
   \begin{equation}\label{proof-B-P-eq15-eq2}
    \int_{0}^{1}\|f_{s}\|_{L^{p}[0,2\pi]}\om(s)s^{t_{n}+1}\,ds
    \le \sum_{i=0}^{\infty}
    \left(\int_{r_{i-1}}^{r_{i}}\sigma(s)s^{p't_{n}+1}\,ds\right)^{\frac{1}{p'}}F_{i},
    \end{equation}
with $F_{i}=(\int_{r_{i-1}}^{r_{i}}\|f_{s}\|_{L^{p}[0,2\pi]}^{p}\nu(s)s\,ds)^{\frac{1}{p}}$ for all $i\in\N\cup\{0\}$.
For $k\in\N\cup\{0\}$, let $A_{k}=(\int_{r_{k-1}}^{r_{k}}M^{p}_{p}(r,P_{\om}^{N}(f))\nu(r)r\,dr)^{\frac{1}{p}}$. It follows from \eqref{proof-B-P-eq15}, \eqref{proof-B-P-eq15-eq2} and Minkowski's inequality that
    \begin{equation}\label{proof-B-P-eq15-eq3}
    \begin{split}
    A_{k}
    &\le\frac{32C_{1}}{(2\pi)^{\frac{1}{p}}}\left(\int_{r_{k-1}}^{r_{k}}
    \left(\sum_{n=0}^{j(N)+1}\frac{r^{t_{n}}\sigma_{p't_{n}+1}^{\frac{1}{p'}}}{\om_{2t_{n}+1}}
    \left(\sum_{i=0}^{\infty}W_{\sigma,p',n,i}^{\frac{1}{p'}}F_{i}\right)\right)^{p}\nu(r)r\,dr\right)^{\frac{1}{p}}\\
    &\le\frac{32C_{1}}{(2\pi)^{\frac{1}{p}}}
    \sum_{n=0}^{j(N)+1}\frac{\sigma_{p't_{n}+1}^{\frac{1}{p'}}}{\om_{2t_{n}+1}}
    \left(\int_{r_{k-1}}^{r_{k}}r^{pt_{n}+1}\nu(r)\,dr\right)^{\frac{1}{p}}
    \left(\sum_{i=0}^{\infty}W_{\sigma,p',n,i}^{\frac{1}{p'}}F_{i}\right)\\
    &\le\frac{32C_{1}}{(2\pi)^{\frac{1}{p}}}\widetilde{D}_{p}(\om,\nu)
    \sum_{n=0}^{\infty}W_{\nu,p,n,k}^{\frac{1}{p}}
    \left(\sum_{i=0}^{\infty}W_{\sigma,p',n,i}^{\frac{1}{p'}}F_{i}\right),
    \quad k\in\N\cup\{0\},
    \end{split}
    \end{equation}
where $\widetilde{D}_{p}(\om,\nu)=\sup_{x\ge0}\frac{\nu_{px+1}^{\frac{1}{p}}\sigma_{p'x+1}^{\frac{1}{p'}}}{\om_{2x+1}}$ and  $W_{\sigma,p',n,i},W_{\nu,p,n,k}$ are defined in the same way as in \eqref{W-def}. Applying \eqref{property-split-eq1} and H\"{o}lder's inequality yields
    \begin{equation}\label{proof-B-P-eq12}
    \begin{split}
    \frac{1}{2}\om_{2t_{n}+1}
    &\le\int_{r_{n-1}}^{r_{n}}\om(s)s^{2t_{n}+1}\,ds
    \le\nu_{pt_{n}+1}^{\frac{1}{p}}\sigma_{p't_{n}+1}^{\frac{1}{p'}}
    W_{\nu,p,n,n}^{\frac{1}{p}}W_{\sigma,p',n,n}^{\frac{1}{p'}}\\
    &\le\widetilde{D}_{p}(\om,\nu)\om_{2t_{n}+1}
    W_{\nu,p,n,n}^{\frac{1}{p}}W_{\sigma,p',n,n}^{\frac{1}{p'}},
    \quad n\in\N\cup\{0\}.
    \end{split}
    \end{equation}
Let $\gamma=\max\{p,p'\}$. It follows from \eqref{proof-B-P-eq12} and the estimate
  \begin{equation}\label{proof-B-P-eq12-eq1adddd}
  1\le \widetilde{D}_{p}(\om,\nu)\le\frac{\om_{1}}{\om_{3}}D_{p}(\om,\nu)
  \end{equation}
that
    \begin{equation}\label{proof-B-P-eq12-eq1}
    \begin{split}
    W_{\nu,p,n,n}^{\frac{1}{p'}}W_{\sigma,p',n,n}^{\frac{1}{p}}
    &=\left(W_{\nu,p,n,n}^{\frac{1}{p}}\right)^{p-1}\left(W_{\sigma,p',n,n}^{\frac{1}{p'}}\right)^{p'-1}
    \ge\left(W_{\nu,p,n,n}^{\frac{1}{p}}W_{\sigma,p',n,n}^{\frac{1}{p'}}\right)^{\gamma-1}\\
    &\ge\left(2\widetilde{D}_{p}(\om,\nu)\right)^{1-\gamma}
    \ge\left(\frac{2\om_{1}D_{p}(\om,\nu)}{\om_{3}}\right)^{1-\gamma},
    \quad n\in\N\cup\{0\}.
    \end{split}
    \end{equation}
By combining \eqref{proof-B-P-eq15-eq3}, \eqref{proof-B-P-eq12-eq1}, H\"{o}lder's inequality and Lemma~\ref{lemma-local-estimate}, we deduce
    \begin{equation*}\label{proof-B-P-eq15-eq5}
    \begin{split}
    \sum_{k=0}^{\infty}A_{k}|B_{k}|
    &\le\frac{32C_{1}}{(2\pi)^{\frac{1}{p}}}\widetilde{D}_{p}(\om,\nu)
    \sum_{k=0}^{\infty}|B_{k}|\left(\sum_{n=0}^{\infty}W_{\nu,p,n,k}^{\frac{1}{p}}
    \left(\sum_{i=0}^{\infty}W_{\sigma,p',n,i}^{\frac{1}{p'}}F_{i}\right)\right)\\
    &=\frac{32C_{1}}{(2\pi)^{\frac{1}{p}}}\widetilde{D}_{p}(\om,\nu)
    \sum_{n=0}^{\infty}\left(\left(\sum_{k=0}^{\infty}|B_{k}|W_{\nu,p,n,k}^{\frac{1}{p}}\right)
    \left(\sum_{i=0}^{\infty}W_{\sigma,p',n,i}^{\frac{1}{p'}}F_{i}\right)\right)\\
    &\le C_2
    \sum_{n=0}^{\infty}W_{\nu,p,n,n}^{\frac{1}{p'}}W_{\sigma,p',n,n}^{\frac{1}{p}}
    \left(\sum_{k=0}^{\infty}|B_{k}|W_{\nu,p,n,k}^{\frac{1}{p}}\right)
    \left(\sum_{i=0}^{\infty}W_{\sigma,p',n,i}^{\frac{1}{p'}}F_{i}\right)\\
    &\le C_2\left(\sum_{n=0}^{\infty}W_{\nu,p,n,n}
    \left(\sum_{k=0}^{\infty}|B_{k}|W_{\nu,p,n,k}^{\frac{1}{p}}\right)^{p'}\right)^{\frac{1}{p'}}
    \left(\sum_{n=0}^{\infty}W_{\sigma,p',n,n}
    \left(\sum_{i=0}^{\infty}W_{\sigma,p',n,i}^{\frac{1}{p'}}F_{i}\right)^{p}\right)^{\frac{1}{p}}\\
    &\le C_2 C(p)^{\frac{1}{p'}}C(p')^{\frac{1}{p}} \|\{B_{k}\}\|_{\ell^{p'}} \|\{F_{i}\}\|_{\ell^{p}},
    \quad \{B_{k}\}\in \ell^{p'},
    \end{split}
    \end{equation*}
where $C_{2}=\frac{32C_{1}}{(2\pi)^{\frac{1}{p}}}\widetilde{D}_{p}(\om,\nu)
    \left(\frac{\om_{3}}{2\om_{1}D_{p}(\om,\nu)}\right)^{1-\gamma}$, and $C(p),C(p')$ are those related to Lemma~\ref{lemma-local-estimate}. Hence, by the duality relation $(\ell^{p})^{\star}\simeq \ell^{p'}$,
    $$
    \left(\sum_{k=0}^{\infty}A_{k}^{p}\right)^{\frac{1}{p}}
    \le C_2 C(p)^{\frac{1}{p'}}C(p')^{\frac{1}{p}}
    \left(\sum_{i=0}^{\infty}F_{i}^{p}\right)^{\frac{1}{p}}.
    $$
Therefore we have
   \begin{equation*}
   \begin{split}
   \|P_{\om}^{N}(f)\|_{L_{\nu}^{p}}
   =2^{\frac{1}{p}}\left(\sum_{k=0}^{\infty}A_{k}^{p}\right)^{\frac{1}{p}}
   &\le 2^{\frac{1}{p}}C_2 C(p)^{\frac{1}{p'}}C(p')^{\frac{1}{p}}
    \left(\sum_{i=0}^{\infty}F_{i}^{p}\right)^{\frac{1}{p}}\\
   &\le M\|f\|_{L_{\nu}^{p}},\quad f\in L_{\nu}^{p}, \quad N\in\N\cup\{0\},
   \end{split}
   \end{equation*}
where
       $$
       M=2^{\gamma-1}\om_{1}^{\gamma}\om_{3}^{-\gamma}C(p)^{\frac{1}{p'}}C(p')^{\frac{1}{p}}32C_{1}
       D_{p}^{\gamma}(\om,\nu).
       $$
Since $P_{\om}^{N}(f)$ converges to $P_{\om}(f)$ uniformly on each compact subset of $\D$, it follows that $P_{\om}(f)\in\mathcal{H}(\D)$. Moreover, using Fatou's lemma gives
   $$
   \|P_{\om}(f)\|_{L_{\nu}^{p}}
   \le M\|f\|_{L_{\nu}^{p}},\quad f\in L_{\nu}^{p},
   $$
and hence, we have proved that $P_{\om}: L_{\nu}^{p}\to L_{\nu}^{p}$ is bounded. This together with $D_{p}(\om,\nu)\le \|P_{\om}\|_{L_{\nu}^{p}\to L_{\nu}^{p}}$, established in \cite[Proposition~1]{PelRosaRat2024}, completes the proof.
\hfill$\Box$

\section{Proof of Theorem~\ref{B-P-sharp}}\label{S-L-P-Sharp}

We first establish some further estimates involving the moments of radial weights. For $0\le t<\infty$, denote
  $$
  M_{t}(r)=M_{t,\om}(r)=\frac{r^{2t}}{\om_{2t+1}},\quad 0\le r<1.
  $$
A direct calculation shows that
       \begin{equation}\label{lemma-weight-moment-eq1-add}
       M_{t_{k}}(r)\le M_{t_{j}}(r),\quad r\in [r_{j-1},r_{j}),\quad k,j\in\N\cup\{0\}.
       \end{equation}
\begin{lemma}\label{lemma-weight-moment1}
Let $\om$ be a radial weight and $0<\alpha<\infty$. Then there exists a constant $C=C(\alpha)>0$ such that
    \begin{equation}\label{lemma-weight-moment-eq1}
    \sum_{i=A}^{B}\left(\frac{M_{t_{i}}(r)}{\max\limits_{A\le j\le B}M_{t_{j}}(r)}\right)^{\alpha}\le C,
    \quad 0<r<1,\quad A,B\in\N\cup\{0\},\quad A\le B.
    \end{equation}
\end{lemma}

\begin{proof}
Fix $r\in(0,1)$ and non-negative integers $A\le B$, and let $m\in[A,B]$ be any integer for which $M_{t_{m}}(r)=\max_{A\le j\le B}M_{t_{j}}(r)$. Observe that $t\mapsto \log M_{t}(r)$ is concave. If $m<B$, then
    $$
    \frac{\log M_{y}(r)-\log M_{x}(r)}{y-x}
    \le  \frac{\log M_{t_{m+1}}(r)-\log M_{t_{m}}(r)}{t_{m+1}-t_{m}}\le 0,
    \quad t_{m+1}\le x< y<\infty.
    $$
Hence $\log M_{t}(r)$ is non-increasing on $[t_{m+1},\infty)$. This together with the identity \eqref{moment-property-eq1} gives
    $$
    \frac{\log M_{t_{i}}(r)+\log M_{t_{i+1}}(r)}{2}+\log 4
    =\log M_{\frac{t_{i}+t_{i+1}}{2}}(r)\le \log M_{t_{i}}(r),
    \quad m+1\le i<B,
    $$
from which we obtain
         \begin{equation*}\label{lemma-weight-moment-eq3}
         M_{t_{i+1}}(r)\le \frac{1}{16} M_{t_{i}}(r),\quad m+1\le i<B.
         \end{equation*}
Similarly, if $m>A$, we have
         \begin{equation*}\label{lemma-weight-moment-eq4}
         M_{t_{i-1}}(r)\le \frac{1}{16} M_{t_{i}}(r),\quad A< i\le m-1.
         \end{equation*}
Then, by the choice of $m$ and iteration, we deduce
       $$
       \frac{M_{t_{i}}(r)}{M_{t_{m}}(r)}
       \le 16^{-\max\{0,|i-m|-1\}},\quad A\le i\le B.
       $$
Consequently, for each fixed $0<\alpha<\infty$,
      $$
      \sum_{i=A}^{B}\left(\frac{M_{t_{i}}(r)}{M_{t_{m}}(r)}\right)^{\alpha}
      \le \sum_{i=A}^{B}16^{-\alpha\max\{0,|i-m|-1\}}
      \le 1+2\sum_{n=0}^{\infty}16^{-\alpha n}
      \le 3+\frac{2}{16^{\alpha}-1},
      $$
which yields \eqref{lemma-weight-moment-eq1}.
\end{proof}

Recall that, for a radial weight $\om$, the sequences $\{t_{j}\}_{j=0}^{\infty}$ and $\{r_{j}\}_{j=-1}^{\infty}$ are those constructed as in Section~\ref{S-B-P}. The study of the optimal exponent requires a more delicate analysis, for which we also need to construct analogous sequences associated with the radial weight $\nu$. Let $\{x_{i}\}_{i=0}^{\infty}$ be the sequence obtained in exactly the same manner as $\{t_{j}\}_{j=0}^{\infty}$, with $\om$ replaced by~$\nu$. Then for $0<p<\infty$, let $s_{i}=\frac{2}{p}x_{i}$ for all $i\in\N\cup\{0\}$. Further, let
     $$
     \rho_{i}=\left(\frac{\nu_{ps_{i+1}+1}}{\nu_{ps_{i}+1}}\right)^{\frac{1}{p(s_{i+1}-s_{i})}},\quad i\in\N\cup\{0\},
     $$
and write $\rho_{-1}=0$. By the estimates \eqref{property-split-eq1} and  \eqref{moment-property-eq2}, it follows that
    \begin{equation}\label{property-split-eq1-general}
    \int_{\rho_{i-1}}^{\rho_{i}}\nu(r)r^{ps_{i}+1}\,dr\ge\frac{1}{2}\nu_{ps_{i}+1},\quad i\in\N\cup\{0\},
    \end{equation}
and
    \begin{equation}\label{weight-more-eq1}
    \frac{r^{pt}}{\nu_{pt+1}}
    \le 16E_{i}(r)^{p},
    \quad 0<r<1, \quad s_{i}\le t\le s_{i+1},\quad i\in\N\cup\{0\},
    \end{equation}
where
     $$
     E_{i}(r)^{p}=E_{i,\nu,p}(r)^{p}=\max\left\{\frac{r^{ps_{i}}}{\nu_{ps_{i}+1}},\frac{r^{ps_{i+1}}}{\nu_{ps_{i+1}+1}}\right\}.
     $$
In the sequel, $\{s_{i}\}_{i=0}^{\infty}$ and $\{\rho_{i}\}_{i=0}^{\infty}$ will always refer to the sequences defined precisely as above.

Our approach to proving Theorem~\ref{B-P-sharp} relies on a decomposition based on the two sequences $\{t_{j}\}_{j=0}^{\infty}$ and $\{s_{i}\}_{i=0}^{\infty}$, whose choices are determined by the weights $\om$ and $\nu$, respectively. Now for each fixed $i\in\N\cup\{0\}$, set $J_{i}=\{j\in\N\cup\{0\}:~s_{i}\le t_{j}<t_{j+1}<s_{i+1}\}$. For every $j\in J_{i}$, choose $l_{j}\in\{j,j+1\}$ freely and denote $u_{j}=t_{l_{j}}$. We further let $b_{j}=b_{j,i}=\min\{u_{j}-s_{i},s_{i+1}-u_{j}\}$. For $m\in\mathbb{Z}$, let $S_{m}^{L}=S_{m,i}^{L}=\{j\in J_{i}:~u_{j}\le \frac{s_{i}+s_{i+1}}{2},~2^{m}\le b_{j}<2^{m+1}\}$, $S_{m}^{R}=S_{m,i}^{R}=\{j\in J_{i}:~u_{j}>\frac{s_{i}+s_{i+1}}{2},~2^{m}\le b_{j}<2^{m+1}\}$, and $S^{0}=S^{0}_{i}=\{j\in J_{i}:~b_{j}=0\}$. Denote $\mathcal{J}^{L}_{i}=\{S_{m}^{L}:~S_{m}^{L}\neq\emptyset,~m\in\mathbb{Z}\}$, $\mathcal{J}^{R}_{i}=\{S_{m}^{R}:~S_{m}^{R}\neq\emptyset,~m\in\mathbb{Z}\}$, and $\mathcal{J}_{i}=\mathcal{J}^{L}_{i}\cup \mathcal{J}^{R}_{i}\cup \{S^{0}\}$. Observe that $J_{i}=\cup_{S\in\mathcal{J}_{i}} S$.

We next establish the following local mass estimate. Recall that $W_{\nu,p,i,k}$ is defined in \eqref{W-def} and we emphasize that the indices $i$ and $k$ correspond to $t_{i}$ and the integration interval $[r_{k-1},r_{k})$, respectively, both related to the weight $\om$. Now we denote
     $$
     V_{\nu,p,i,k}=\int_{r_{k-1}}^{r_{k}}E_{i}(r)^{p}\nu(r)r\,dr,\quad i,k\in\N\cup\{0\}.
     $$
In contrast to $W_{\nu,p,i,k}$, the index $i$ in $V_{\nu,p,i,k}$ corresponds to $s_{i}$ and $s_{i+1}$ through $E_{i}$, whereas $k$ still corresponds to the interval $[r_{k-1},r_{k})$.

\begin{lemma}\label{local-mass-le1}
Let $1<p<\infty$, $0<q<\infty$ and $\nu$ be a radial weight. Then there exists a constant $C=C(p,q)>0$ such that
   \begin{equation*}\label{local-mass-eq1}
   \sum_{j\in S} W_{\nu,p,l_{j},l_{j}}^{q} A_{j}
   \le C\left(\sum_{j\in S} V_{\nu,p,i,l_{j}}\right)^{q}\left(\sum_{j\in S} A_{j}^{p}\right)^{\frac{1}{p}},
   \quad S\in\mathcal{J}_{i}, \quad i\in\N\cup\{0\},\quad A_{j}\ge0.
   \end{equation*}
\end{lemma}

\begin{proof}  Observe that $\rho_{i}\in(0,1)$ and $E_{i}(\rho_{i})^{p}=\frac{\rho_{i}^{ps_{i}}}{\nu_{ps_{i}+1}}=\frac{\rho_{i}^{ps_{i+1}}}{\nu_{ps_{i+1}+1}}$ for all $i\in\N\cup\{0\}$. Fix a non-negative integer $i$ and a non-empty $S\in\mathcal{J}_{i}$.
Set $m_{1}=\min_{j\in S}l_{j}$ and $m_{2}=\max_{j\in S}l_{j}$. Then $t_{m_{1}}=\min_{j\in S}u_{j}$ and $t_{m_{2}}=\max_{j\in S}u_{j}$. Choose an integer $m_{0}\in[m_{1},m_{2}]$ such that $M_{t_{m_{0}}}(\rho_{i})=\max_{m_{1}\le l\le m_{2}} M_{t_{l}}(\rho_{i})$. Since
    $
    |u_{j}-t_{m_{0}}|\le t_{m_{2}}-t_{m_{1}}\le 2^{m}
    $
and  $s_{i}+2^{m}\le u_{j}\le s_{i+1}-2^{m},$ valid for all $j\in S$ with $S\in\{S_{m}^{L},S_{m}^{R}\}$ and $m\in\mathbb{Z}$,
we have
    $$
    s_{i}\le 2u_{j}-t_{m_{0}}\le s_{i+1}, \quad j\in S,\quad S\in\mathcal{J}_{i}.
    $$
This together with \eqref{weight-more-eq1} and the estimate
    $$
    \left(\frac{r}{\rho_{i}}\right)^{px}
    \le\max\left\{\left(\frac{r}{\rho_{i}}\right)^{ps_{i}},\left(\frac{r}{\rho_{i}}\right)^{ps_{i+1}}\right\},
    \quad s_{i}\le x\le s_{i+1}, \quad 0<r<1,
    $$
shows that
    \begin{equation}\label{local-mass-eq2}
    \begin{split}
    \frac{r^{pu_{j}}}{\nu_{pu_{j}+1}}
    =\frac{\rho_{i}^{pu_{j}}}{\nu_{pu_{j}+1}}\left(\frac{r}{\rho_{i}}\right)^{pu_{j}}
    &\le 16 E_{i}(\rho_{i})^{p}\left(\frac{r}{\rho_{i}}\right)^{pu_{j}}\\
    &\le 16 E_{i}(r)^{p}\left(\frac{r}{\rho_{i}}\right)^{p(t_{m_{0}}-u_{j})},\quad 0<r<1,\quad j\in S.
    \end{split}
    \end{equation}
Moreover, by \eqref{lemma-weight-moment-eq1-add}, we obtain
     $$
     \frac{M_{u_{j}}(\rho_{i})}{M_{t_{m_{0}}}(\rho_{i})}\left(\frac{r}{\rho_{i}}\right)^{2(u_{j}-t_{m_{0}})}
     =\frac{M_{u_{j}}(r)}{M_{t_{m_{0}}}(r)}\ge 1,
     \quad r_{l_{j}-1}\le r<r_{l_{j}},\quad j\in S.
     $$
This combined with \eqref{local-mass-eq2} yields
    $$
    \frac{r^{pu_{j}}}{\nu_{pu_{j}+1}}
    \le 16 E_{i}(r)^{p}\left(\frac{M_{u_{j}}(\rho_{i})}{M_{t_{m_{0}}}(\rho_{i})}\right)^{\frac{p}{2}},
    \quad r_{l_{j}-1}\le r<r_{l_{j}},\quad j\in S.
    $$
Hence
    \begin{equation}\label{local-mass-eq3}
    W_{\nu,p,l_{j},l_{j}}
    \le 16\left(\frac{M_{u_{j}}(\rho_{i})}{M_{t_{m_{0}}}(\rho_{i})}\right)^{\frac{p}{2}}V_{\nu,p,i,l_{j}},\quad j\in S.
    \end{equation}
First let $q\in[\frac{1}{p'},\infty)$. Since $M_{u_{j}}(\rho_{i})\le M_{t_{m_{0}}}(\rho_{i})$, by \eqref{local-mass-eq3} and H\"{o}lder's inequality, we have
    \begin{equation*}\label{local-mass-eq4}
    \begin{split}
    \sum_{j\in S} W_{\nu,p,l_{j},l_{j}}^{q} A_{j}
    \le 16^{q}\sum_{j\in S} V_{\nu,p,i,l_{j}}^{q} A_{j}
    &\le 16^{q}\left(\sum_{j\in S}V_{\nu,p,i,l_{j}}^{qp'}\right)^{\frac{1}{p'}}
    \left(\sum_{j\in S} A_{j}^{p}\right)^{\frac{1}{p}}\\
    &\le 16^{q}\left(\sum_{j\in S} V_{\nu,p,i,l_{j}}\right)^{q}\left(\sum_{j\in S} A_{j}^{p}\right)^{\frac{1}{p}},
    \quad A_{j}\ge0.
    \end{split}
    \end{equation*}
Next let $q\in(0,\frac{1}{p'})$. It follows from \eqref{local-mass-eq3} and H\"{o}lder's inequality that
    \begin{equation*}\label{local-mass-eq5}
    \begin{split}
    \sum_{j\in S} W_{\nu,p,l_{j},l_{j}}^{q} A_{j}
    &\le 16^{q}\sum_{j\in S} \left(\frac{M_{u_{j}}(\rho_{i})}{M_{t_{m_{0}}}(\rho_{i})}\right)^{\frac{pq}{2}} V_{\nu,p,i,l_{j}}^{q} A_{j}\\
    &\le 16^{q}
    \left(\sum_{j\in S}\left(\frac{M_{u_{j}}(\rho_{i})}{M_{t_{m_{0}}}(\rho_{i})}\right)
    ^{\frac{pq}{2\left(\frac{1}{p'}-q\right)}}\right)^{\frac{1}{p'}-q}
    \left(\sum_{j\in S}V_{\nu,p,i,l_{j}}\right)^{q}
    \left(\sum_{j\in S} A_{j}^{p}\right)^{\frac{1}{p}},
    \quad A_{j}\ge0,
    \end{split}
    \end{equation*}
where, by the fact that $\#\{j\in S:~l_{j}=l\}\le 2$ for all $l\in\N\cup\{0\}$ and an application of Lemma~\ref{lemma-weight-moment1}, we deduce
    \begin{equation*}\label{local-mass-eq6}
    \sum_{j\in S}\left(\frac{M_{u_{j}}(\rho_{i})}{M_{t_{m_{0}}}(\rho_{i})}\right)
    ^{\frac{pq}{2\left(\frac{1}{p'}-q\right)}}
    =\sum_{l=m_{1}}^{m_{2}}\sum_{\substack{j\in S\\ l_j=l}}\left(\frac{M_{u_{j}}(\rho_{i})}{M_{t_{m_{0}}}(\rho_{i})}\right)
    ^{\frac{pq}{2\left(\frac{1}{p'}-q\right)}}
    \le2\sum_{l=m_{1}}^{m_{2}}\left(\frac{M_{t_{l}}(\rho_{i})}{M_{t_{m_{0}}}(\rho_{i})}\right)
    ^{\frac{pq}{2\left(\frac{1}{p'}-q\right)}}
    \lesssim 1,
    \end{equation*}
where the constant involved in the last step depends only on $p$ and $q$. This completes the proof.
\end{proof}

Before proceeding to the proof of Theorem~\ref{B-P-sharp}, we establish the following summation estimate, which allows us to combine the local mass estimates obtained in Lemma~\ref{local-mass-le1}. Although this estimate follows readily from the classical Littlewood-Paley theorem, we include its proof to make the role of the grouping introduced above more transparent. For a bounded interval $I\subset\mathbb{R}$, define
    $$
    \Delta_{I}(h)(e^{i\theta})
    =\sum_{n\in\mathbb{Z}\cap I}\widehat{h}(n)e^{in\theta}, \quad h\in L^{p}[0,2\pi].
    $$
For simplicity, we write $\Delta_{j}=\Delta_{[t_{j},t_{j+1})}$ for all $j\in\N\cup\{0\}$.

\begin{lemma}\label{square-lemma}
Let $2\le p<\infty$. Then there exists a constant $C=C(p)>0$ such that
      $$
      \left\|\sum_{j\in J_{i}}\Delta_{j}(h)\right\|_{L^{p}[0,2\pi]}^{2}
      \le C\sum_{S\in\mathcal{J}_{i}}\left(\sum_{j\in S}\left\|\Delta_{j}(h)\right\|_{L^{p}[0,2\pi]}\right)^{2},
      \quad h\in L^{p}[0,2\pi],\quad i\in\N\cup\{0\}.
      $$
\end{lemma}

\begin{proof}
Fix $i\in\N\cup\{0\}$ and let
     $$
     \widetilde{\Delta_{j}}(h)(e^{i\theta})=e^{-i\lceil s_{i}\rceil\theta}\Delta_{j}(h)(e^{i\theta}),
     \quad j\in\N\cup\{0\},\quad \theta\in [0,2\pi],\quad h\in L^{p}[0,2\pi].
     $$
Observe that $n-\lceil s_{i}\rceil\ge0$ when $j\in J_{i}$ and $n\in [t_{j},t_{j+1})\cap \mathbb{Z}$. For each $S\in\mathcal{J}_{i}^{L}\cup\{S^{0}\}$, set $H_{S}(e^{i\theta})=\sum_{j\in S}\widetilde{\Delta_{j}}(h)(e^{i\theta})$ for all $\theta\in[0,2\pi]$. We further define intervals $B_{k}$ such that $B_{k}=[2^{k},2^{k+1})$ when $k\in\N\cup\{0\}$ and $B_{-1}=[0,1)$. Now we show that
    \begin{equation}\label{square-lemma-eq1}
    \#\left\{S\in\mathcal{J}_{i}^{L}\cup\{S^{0}\}:~\Delta_{B_{k}}(H_{S})\not\equiv 0 \right\}\le 3,\quad k\in\N\cup\{0\}\cup\{-1\}.
    \end{equation}
Let first $k=-1$. If $\Delta_{B_{k}}(H_{S})\not\equiv 0 $, there exists $j\in S$ such that $\Delta_{B_{-1}}(\widetilde{\Delta_{j}}(h))\not\equiv 0$, and hence $\lceil s_{i}\rceil\in[t_{j},t_{j+1})$. Therefore $\#\left\{S:~\Delta_{B_{-1}}(H_{S})\not\equiv 0 \right\}\le 1$. Next let $k\in\N\cup\{0\}$. It suffices to consider those $j\in S$ for which $\Delta_{B_{k}}(\widetilde{\Delta_{j}}(h))\not\equiv 0$. Observe that $n-s_{i}\in[2^{k},2^{k+1})\cap[t_{j}-s_{i},t_{j+1}-s_{i})$ and $b_{j}\in \{t_{j}-s_{i},t_{j+1}-s_{i}\}$. We first assume $b_{j}\in [2^{k},2^{k+1})$, which implies $j\in S_{k}^{L}$. Assume next $b_{j}\notin[2^{k},2^{k+1})$. Then $(t_{j}-s_{i},t_{j+1}-s_{i}]\cap\{2^{k},2^{k+1}\}\neq\emptyset$, and hence there are at most two such $j$. Therefore \eqref{square-lemma-eq1} is valid.

Let $H^{L}=\sum_{S\in\mathcal{J}_{i}^{L}\cup\{S^{0}\}}H_{S}$. By applying the classical Littlewood-Paley theorem (see for example \cite{Car2026,EG1977,LP1931,LP1936}), Cauchy-Schwarz's inequality, \eqref{square-lemma-eq1}, the hypothesis that $p\ge 2$ and another application of the Littlewood-Paley theorem, we deduce
     \begin{equation*}
     \begin{split}
     &\left\|H^{L}\right\|_{L^{p}[0,2\pi]}^{2}
     \asymp\left\|\sum_{k=-1}^{\infty}\left|\Delta_{B_{k}}\left(H^{L}\right)\right|^{2}\right\|_{L^{\frac{p}{2}}[0,2\pi]}
     \le\left\|\sum_{k=-1}^{\infty}\left(\sum_{S\in\mathcal{J}_{i}^{L}\cup\{S^{0}\}}
     \left|\Delta_{B_{k}}(H_{S})\right|\right)^{2}\right\|_{L^{\frac{p}{2}}[0,2\pi]}\\
     &\quad\le 3\left\|\sum_{k=-1}^{\infty}\left(\sum_{S\in\mathcal{J}_{i}^{L}\cup\{S^{0}\}}
     \left|\Delta_{B_{k}}(H_{S})\right|^{2}\right)\right\|_{L^{\frac{p}{2}}[0,2\pi]}
     \le 3\sum_{S\in\mathcal{J}_{i}^{L}\cup\{S^{0}\}}\left\|\sum_{k=-1}^{\infty} \left|\Delta_{B_{k}}(H_{S})\right|^{2}
     \right\|_{L^{\frac{p}{2}}[0,2\pi]}\\
     &\quad \asymp\sum_{S\in\mathcal{J}_{i}^{L}\cup\{S^{0}\}}\|H_{S}\|_{L^{p}[0,2\pi]}^{2}
     =\sum_{S\in\mathcal{J}_{i}^{L}\cup\{S^{0}\}}\left\|\sum_{j\in S}\Delta_{j}(h)\right\|_{L^{p}[0,2\pi]}^{2}
     \le\sum_{S\in\mathcal{J}_{i}^{L}\cup\{S^{0}\}}\left(\sum_{j\in S}
     \left\|\Delta_{j}(h)\right\|_{L^{p}[0,2\pi]}\right)^{2}.
     \end{split}
     \end{equation*}
The case $S\in\mathcal{J}_{i}^{R}$ follows by a similar argument with the choice $\widetilde{\Delta_{j}}(h)(e^{i\theta})=e^{i\lfloor s_{i+1}\rfloor\theta}\Delta_{j}(h)(e^{-i\theta})$, and therefore the proof is complete.
\end{proof}

\medskip

With all the preparations in hand, we now prove Theorem~\ref{B-P-sharp}.

\medskip

\noindent\emph{Proof of Theorem~\ref{B-P-sharp}}. Assume $D_{p}(\om,\nu)<\infty$. We first let $p=2$. By \eqref{proof-B-P-eq9}, Cauchy-Schwarz's inequality and Parseval's identity, we have
    \begin{equation}\label{proof-B-P-eq-p=2}
    \begin{split}
    \|P_{\om}^{N}(f)\|_{L_{\nu}^{2}}^{2}
    &=2\sum_{n=0}^{N}\frac{\nu_{2n+1}}{\om_{2n+1}^{2}}\left|\int_{0}^{1}\widehat{f_{s}}(n)\om(s)s^{n+1}\,ds\right|^{2}\\
    &\le 2\sum_{n=0}^{N}\frac{\nu_{2n+1}\sigma_{2n+1}}{\om_{2n+1}^{2}}\left(\int_{0}^{1}|\widehat{f_{s}}(n)|^{2}\nu(s)s\,ds\right)\\
    &\le 2 D_{2}^{2}(\om,\nu)\int_{0}^{1}\left(\sum_{n=0}^{N}|\widehat{f_{s}}(n)|^{2}\right)\nu(s)s\,ds
    \le D_{2}^{2}(\om,\nu)\|f\|_{L_{\nu}^{2}}^{2},\quad f\in L_{\nu}^{2}.
    \end{split}
    \end{equation}
Next let $p\in(1,\infty)\setminus\{2\}$. For $f\in L_{\nu}^{p}$, let $F(re^{i\theta})=f(re^{i\theta})\frac{\om(r)}{\sigma(r)}$ whenever $\om(r)>0$ and let $F$ vanish elsewhere. For each fixed $N\in \N\cup\{0\}$, define
    $$
    Q_{\sigma}^{N}(F)(re^{i\theta})
    =\sum_{n=0}^{N}\frac{r^{n}e^{in\theta}}{\om_{2n+1}}\int_{0}^{1}\widehat{F_{s}}(n)\sigma(s)s^{n+1}\,ds,
    \quad re^{i\theta}\in\D.
    $$
Since $\widehat{F_{s}}(n)\sigma(s)=\widehat{f_{s}}(n)\om(s)$, it follows from \eqref{proof-B-P-eq9} that $P_{\om}^{N}(f)=Q_{\sigma}^{N}(F)$. This together with the estimate $\|F\|_{L_{\sigma}^{p}}\le \|f\|_{L_{\nu}^{p}}$ and Fatou's lemma shows that it suffices to prove
   \begin{equation}\label{sharp-eq1}
   \|Q_{\sigma}^{N}(F)\|_{L_{\nu}^{p}}
   \lesssim D^{\frac{\max\{p,p'\}}{2}}_{p}(\om,\nu)\|F\|_{L_{\sigma}^{p}},
   \quad F\in L_{\sigma}^{p},\quad N\in\N\cup\{0\}.
   \end{equation}

First let $2<p<\infty$. By \eqref{proof-B-P-eq2} and \eqref{proof-B-P-eq10} with $f_{s}=\Delta_{j}(F_{s})$, we deduce
   \begin{equation*}\label{sharp-start-eq1}
   \left\|\Delta_{[0,N]}\left(\Delta_{j}(F_{s})\right)\right\|_{L^{p}[0,2\pi]}
   \lesssim \left\|\Delta_{j}(F_{s})\right\|_{L^{p}[0,2\pi]},
   \quad F\in L_{\sigma}^{p},\quad j,N\in\N\cup\{0\},\quad 0\le s<1,
   \end{equation*}
and
   \begin{equation*}\label{sharp-start-eq2}
   \sum_{\substack{0\le n\le N\\ t_{j}\le n<t_{j+1}}}a_{n}\widehat{F_{s}}(n)e^{in\theta}
   =a_{N}\Delta_{[0,N]}\left(\Delta_{j}(F_{s})\right)
   +\sum_{n=0}^{N-1}(a_{n}-a_{n+1})
   \Bigl(\Delta_{[0,n]}\left(\Delta_{j}(F_{s})\right)\Bigr),
   \quad a_{n}\in\mathbb{C},
  \end{equation*}
respectively.
Choose $a_{n}=\frac{(rs)^{n}}{\om_{2n+1}}\chi_{[t_{j},t_{j+1})}(n)$. Hence, by \eqref{proof-B-P-eq6add-new} and \eqref{moment-property-eq2}, we deduce
    $$
    \Bigl\|\sum_{\substack{0\le n\le N\\ t_{j}\le n<t_{j+1}}}
    \frac{(rs)^{n}}{\om_{2n+1}}\widehat{F_{s}}(n)e^{in\theta}\Bigr\|_{L^{p}[0,2\pi]}
    \lesssim \left\|\Delta_{j}(F_{s})\right\|_{L^{p}[0,2\pi]}\sum_{l=j}^{j+1}\frac{(rs)^{t_{l}}}{\om_{2t_{l}+1}},
   \quad F\in L_{\sigma}^{p},\quad j,N\in\N\cup\{0\}.
    $$
This combined with Minkowski's inequality gives
   \begin{equation}\label{sharp-start-eq6}
   \begin{split}
   &M_{p}\left(r,\Delta_{j}\left(Q_{\sigma}^{N}(F)\right)\right)
   \le (2\pi)^{-\frac{1}{p}}\int_{0}^{1}\Bigl\lVert\sum_{\substack{0\le n\le N\\ t_{j}\le n<t_{j+1}}}\frac{(rs)^{n}}{\om_{2n+1}}\widehat{F_{s}}(n)e^{in\theta}\Bigr\rVert_{L^{p}[0,2\pi]}\sigma(s)s\,ds\\
   &\quad\lesssim\int_{0}^{1} \left\|\Delta_{j}(F_{s})\right\|_{L^{p}[0,2\pi]}
   \left(\sum_{l=j}^{j+1}\frac{(rs)^{t_{l}}}{\om_{2t_{l}+1}}\right)\sigma(s)s\,ds,
   \quad 0\le r<1,\quad j,N\in\N\cup\{0\}.
   \end{split}
   \end{equation}
An argument similar to that used in \eqref{proof-B-P-eq12} shows that
   $$
   \Biggl(\frac{\nu_{pt_{l}+1}^{\frac{1}{p}}\sigma_{p't_{l}+1}^{\frac{1}{p'}}}{\om_{2t_{l}+1}}\Biggr)^{-1}
   \le
   2W_{\nu,p,l,l}^{\frac{1}{p}},\quad l\in\N\cup\{0\}.
   $$
Then, by \eqref{proof-B-P-eq12-eq1adddd},
    \begin{equation}\label{sharp-start-eq7}
    \frac{\nu_{pt_{l}+1}^{\frac{1}{p}}\sigma_{p't_{l}+1}^{\frac{1}{p'}}}{\om_{2t_{l}+1}}
    \lesssim D_{p}^{\frac{p}{2}}(\om,\nu) W_{\nu,p,l,l}^{\frac{p-2}{2p}},\quad l\in\N\cup\{0\}.
    \end{equation}
Let
    $$
    A_{j,l}=\int_{0}^{1}\frac{s^{t_{l}}}{\sigma_{p't_{l}+1}^{\frac{1}{p'}}}
    \left\|\Delta_{j}(F_{s})\right\|_{L^{p}[0,2\pi]}\sigma(s)s\,ds
    $$
if $t_{j}\in[0,N]$ and $A_{j,l}=0$ otherwise.
By \eqref{sharp-start-eq6} and \eqref{sharp-start-eq7}, we have
     \begin{equation}\label{sharp-start-eq8}
     M_{p}\left(r,\Delta_{j}\left(Q_{\sigma}^{N}(F)\right)\right)
     \lesssim D_{p}^{\frac{p}{2}}(\om,\nu) \sum_{l=j}^{j+1}\frac{r^{t_{l}}}{\nu_{pt_{l}+1}^{\frac{1}{p}}}
     W_{\nu,p,l,l}^{\frac{p-2}{2p}} A_{j,l},
     \quad 0\le r<1,\quad j,N\in\N\cup\{0\}.
     \end{equation}

Observe that for $l\in\N\cup\{0\}$, there exists a unique non-negative integer $i(l)$ such that $s_{i(l)}\le t_{l}<s_{i(l)+1}$. Now define $\mathcal{L}=\{j\in\N\cup\{0\}:~i(j)\neq i(j+1)\}$. Then $\N\cup\{0\}=(\cup_{i=0}^{\infty}J_{i})\cup \mathcal{L}$. First, by \eqref{sharp-start-eq8}, \eqref{weight-more-eq1}, H\"{o}lder's inequality and the fact that $\#\{j\in\mathcal{L}:~i(j)=i~\text{or}~i(j+1)=i\}\le 2$ for each fixed $i\in\N\cup\{0\}$, we obtain
     \begin{equation}\label{sharp-start-eq9}
     \begin{split}
     &M_{p}\left(r,\sum_{j\in\mathcal{L}}\Delta_{j}\left(Q_{\sigma}^{N}(F)\right)\right)
     \le\sum_{j\in\mathcal{L}}M_{p}\left(r,\Delta_{j}\left(Q_{\sigma}^{N}(F)\right)\right)\\
     &\quad\lesssim  D_{p}^{\frac{p}{2}}(\om,\nu)\sum_{j\in\mathcal{L}} \sum_{l=j}^{j+1}\frac{r^{t_{l}}}{\nu_{pt_{l}+1}^{\frac{1}{p}}}
     W_{\nu,p,l,l}^{\frac{p-2}{2p}} A_{j,l}
     \lesssim D_{p}^{\frac{p}{2}}(\om,\nu)\sum_{j\in\mathcal{L}} \sum_{l=j}^{j+1}E_{i(l)}(r)A_{j,l}\\
     &\quad=D_{p}^{\frac{p}{2}}(\om,\nu)\sum_{i=0}^{\infty}E_{i}(r)
     \Biggl(\sum_{\substack{j\in\mathcal{L},~l\in\{j,j+1\}\\ i(l)=i}}A_{j,l}\Biggr)
     \le 2^{\frac{1}{p'}}D_{p}^{\frac{p}{2}}(\om,\nu)\sum_{i=0}^{\infty}E_{i}(r)Y_{i},
     \end{split}
     \end{equation}
where
     $$
     Y_{i}^{p}
     =\sum_{\substack{j\in\N\cup\{0\},~l\in\{j,j+1\}\\ i(l)=i}}A_{j,l}^{p},
     \quad i\in\N\cup\{0\}.
     $$

We next consider the case $i(j)=i(j+1)$. Observe that $i(j)=i(j+1)=i$ when $j\in J_{i}$. Now choose $l_{j}\in\{j,j+1\}$
such that $W_{\nu,p,l_{j},l_{j}}^{\frac{p-2}{2p}} A_{j,l_{j}}=\max_{l\in \{j,j+1\}}W_{\nu,p,l,l}^{\frac{p-2}{2p}} A_{j,l}$.
Hence, by \eqref{sharp-start-eq8} and \eqref{weight-more-eq1},
    $$
    M_{p}\left(r,\Delta_{j}\left(Q_{\sigma}^{N}(F)\right)\right)
     \lesssim D_{p}^{\frac{p}{2}}(\om,\nu) E_{i}(r)W_{\nu,p,l_{j},l_{j}}^{\frac{p-2}{2p}} A_{j,l_{j}},
     \quad j\in J_{i},\quad i\in\N\cup\{0\}.
    $$
This combined with Lemma~\ref{square-lemma}, Lemma~\ref{local-mass-le1} and H\"{o}lder's inequality yields
     \begin{equation*}
     \begin{split}
     M_{p}^{2}\left(r,\sum_{j\in J_{i}}\Delta_{j}\left(Q_{\sigma}^{N}(F)\right)\right)
     &\lesssim\sum_{S\in \mathcal{J}_{i}}\left(\sum_{j\in S}
     M_{p}\left(r,\Delta_{j}\left(Q_{\sigma}^{N}(F)\right)\right)\right)^{2}\\
     &\lesssim  D_{p}^{p}(\om,\nu) E_{i}(r)^{2}\sum_{S\in \mathcal{J}_{i}}\left(\sum_{j\in S}
     W_{\nu,p,l_{j},l_{j}}^{\frac{p-2}{2p}} A_{j,l_{j}}\right)^{2}\\
     &\lesssim D_{p}^{p}(\om,\nu) E_{i}(r)^{2}\sum_{S\in \mathcal{J}_{i}}
     \left(\sum_{j\in S} V_{\nu,p,i,l_{j}}\right)^{\frac{p-2}{p}}
     \left(\sum_{j\in S}A_{j,l_{j}}^{p}\right)^{\frac{2}{p}}\\
     &\le D_{p}^{p}(\om,\nu) E_{i}(r)^{2}
     \left(\sum_{j\in J_{i}} V_{\nu,p,i,l_{j}}\right)^{\frac{p-2}{p}}
     \left(\sum_{j\in J_{i}}A_{j,l_{j}}^{p}\right)^{\frac{2}{p}},
     \quad i\in\N\cup\{0\},
     \end{split}
     \end{equation*}
where
    $$
    \sum_{j\in J_{i}} V_{\nu,p,i,l_{j}}
    \le 2\sum_{l=0}^{\infty}V_{\nu,p,i,l}
    \le 4.
    $$
Therefore
      $$
      M_{p}\left(r,\sum_{j\in J_{i}}\Delta_{j}\left(Q_{\sigma}^{N}(F)\right)\right)
      \lesssim D_{p}^{\frac{p}{2}}(\om,\nu) E_{i}(r)Y_{i},\quad i\in\N\cup\{0\}.
      $$
This together with \eqref{sharp-start-eq9} shows that
      \begin{equation}\label{sharp-start-eq15}
      M_{p}\left(r,Q_{\sigma}^{N}(F)\right)
      \lesssim D_{p}^{\frac{p}{2}}(\om,\nu)\sum_{i=0}^{\infty}E_{i}(r)Y_{i},\quad 0\le r<1.
      \end{equation}
Replacing $\om$ and its associated sequences by those of $\nu$ in \eqref{W-def}, we denote
      \begin{equation*}
      \widetilde{W}_{\nu,p,i,k}=\frac{1}{\nu_{ps_{i}+1}}\int_{\rho_{k-1}}^{\rho_{k}}\nu(r)r^{ps_{i}+1}\,dr,\quad i,k\in\N\cup\{0\}.
      \end{equation*}
Lemma~\ref{lemma-local-estimate} remains valid with $W$ replaced by $\widetilde{W}$. Then, by two applications of H\"{o}lder's inequality, \eqref{property-split-eq1-general} and Lemma~\ref{lemma-local-estimate}, we obtain
     \begin{equation*}\label{sharp-start-eq10}
     \begin{split}
     \Biggl|\int_{0}^{1}\Biggl(\sum_{i=0}^{\infty}\frac{r^{s_{i}}}
     {\nu_{ps_{i}+1}^{\frac{1}{p}}}Y_{i}\Biggr)\Phi(r)\nu(r)r\,dr\Biggr|
     &\le\|\{Y_{i}\}\|_{\ell^{p}}
     \Biggl(\sum_{i=0}^{\infty}\Biggl(\int_{0}^{1}\frac{r^{s_{i}}}{\nu_{ps_{i}+1}^{\frac{1}{p}}}
     |\Phi(r)|\nu(r)r\,dr\Biggr)^{p'}\Biggr)^{\frac{1}{p'}}\\
     &\le\|\{Y_{i}\}\|_{\ell^{p}}\Biggl(\sum_{i=0}^{\infty}\Biggl(\sum_{k=0}^{\infty}\widetilde{W}_{\nu,p,i,k}^{\frac{1}{p}}c_{k}
     \Biggr)^{p'}\Biggr)^{\frac{1}{p'}}\\
     &\le2^{\frac{1}{p'}}\|\{Y_{i}\}\|_{\ell^{p}}\Biggl(\sum_{i=0}^{\infty}\widetilde{W}_{\nu,p,i,i}
     \Biggl(\sum_{k=0}^{\infty}\widetilde{W}_{\nu,p,i,k}^{\frac{1}{p}}c_{k}\Biggr)^{p'}\Biggr)^{\frac{1}{p'}}\\
     &\lesssim\|\{Y_{i}\}\|_{\ell^{p}}\Biggl(\int_{0}^{1}|\Phi(r)|^{p'}\nu(r)r\,dr\Biggr)^{\frac{1}{p'}},
     \quad \Phi(z)=\Phi(|z|),\quad \Phi\in L_{\nu}^{p'},
     \end{split}
     \end{equation*}
where $c_{k}=(\int_{\rho_{k-1}}^{\rho_{k}}|\Phi(r)|^{p'}\nu(r)r\,dr)^{\frac{1}{p'}}$. This estimate, together with the fact that $\sum_{i=0}^{\infty}\frac{r^{s_{i+1}}}{\nu_{ps_{i+1}+1}^{1/p}}Y_{i}
=\sum_{i=0}^{\infty}\frac{r^{s_{i}}}{\nu_{ps_{i}+1}^{1/p}}X_{i}$ with $X_{i}=Y_{i-1}$ when $i\in\N$ and $X_{i}=0$ when $i=0$, shows that
    $$
    \Biggl|\int_{0}^{1}\Biggl(\sum_{i=0}^{\infty}\frac{r^{s_{i+1}}}
     {\nu_{ps_{i+1}+1}^{\frac{1}{p}}}Y_{i}\Biggr)\Phi(r)\nu(r)r\,dr\Biggr|
     \lesssim \|\{Y_{i}\}\|_{\ell^{p}}\Biggl(\int_{0}^{1}|\Phi(r)|^{p'}\nu(r)r\,dr\Biggr)^{\frac{1}{p'}},
     \quad \Phi(z)=\Phi(|z|),\quad \Phi\in L_{\nu}^{p'}.
    $$
Hence
    $$
    \int_{0}^{1}\Biggl|\sum_{i=0}^{\infty}E_{i}(r)Y_{i}\Biggr|^{p}\nu(r)r\,dr
    \lesssim \|\{Y_{i}\}\|_{\ell^{p}}^{p}.
    $$
This combined with \eqref{sharp-start-eq15}, H\"{o}lder's inequality, subadditivity and Rubio de Francia's inequality \cite{KP2006,Rubio1985} yields
     \begin{equation*}
     \begin{split}
     \|Q_{\sigma}^{N}(F)\|_{L_{\nu}^{p}}^{p}
     &\lesssim D_{p}^{\frac{p^{2}}{2}}(\om,\nu)\|\{Y_{i}\}\|_{\ell^{p}}^{p}
     =D_{p}^{\frac{p^{2}}{2}}(\om,\nu)\sum_{t_{j}\le N}\sum_{l=j}^{j+1}A_{j,l}^{p}\\
     &\le D_{p}^{\frac{p^{2}}{2}}(\om,\nu)\sum_{t_{j}\le N}\sum_{l=j}^{j+1}
     \left(\int_{0}^{1}\left\|\Delta_{j}(F_{s})\right\|_{L^{p}[0,2\pi]}^{p}\sigma(s)s\,ds\right)\\
     &\le2D_{p}^{\frac{p^{2}}{2}}(\om,\nu)\int_{0}^{1}\left(\int_{0}^{2\pi}
     \left(\sum_{t_{j}\le N}\left|\Delta_{j}(F_{s})(e^{i\theta})\right|^{p}\right)\,d\theta\right)\sigma(s)s\,ds\\
     &\le2D_{p}^{\frac{p^{2}}{2}}(\om,\nu)\int_{0}^{1}\left(\int_{0}^{2\pi}
     \left(\sum_{t_{j}\le N}
     \left|\Delta_{j}(F_{s})(e^{i\theta})\right|^{2}\right)^{\frac{p}{2}}\,d\theta\right)\sigma(s)s\,ds\\
     &\lesssim D_{p}^{\frac{p^{2}}{2}}(\om,\nu)\|F\|^{p}_{L_{\sigma}^{p}},\quad F\in L_{\sigma}^{p},\quad N\in\N\cup\{0\},
     \end{split}
     \end{equation*}
which proves \eqref{sharp-eq1}.

\medskip

Now let $1<p<2$. Observe that $\langle Q_{\sigma}^{N}(F),G\rangle_{L_{\nu}^{2}}=\langle F,(Q_{\sigma}^{N})^{\star}(G)\rangle_{L_{\sigma}^{2}}$, where
    $$
    (Q_{\sigma}^{N})^{\star}(G)(re^{i\theta})
    =\sum_{n=0}^{N}\frac{r^{n}e^{in\theta}}{\om_{2n+1}}\int_{0}^{1}\widehat{G_{s}}(n)\nu(s)s^{n+1}\,ds,
    \quad G\in L_{\nu}^{p'},\quad N\in\N\cup\{0\},
    \quad re^{i\theta}\in\D.
    $$
Note that in the proof of \eqref{sharp-eq1} for $2<p<\infty$ we have used the definition of $\sigma$ only through the identity $\omega=\nu^{\frac{1}{p}}\sigma^{\frac{1}{p'}}$. Applying the preceding argument with $p$, $\nu$ and $\sigma$ replaced by $p'$, $\sigma$ and $\nu$, respectively, and using H\"{o}lder's inequality, we obtain
    \begin{equation*}
    \begin{split}
    \|Q_{\sigma}^{N}(F)\|_{L_{\nu}^{p}}
    &=\sup_{\{G:~\|G\|_{L_{\nu}^{p'}}\le1\}}\left|\langle Q_{\sigma}^{N}(F),G\rangle_{L_{\nu}^{2}}\right|
    =\sup_{\{G:~\|G\|_{L_{\nu}^{p'}}\le1\}}\left|\langle F,(Q_{\sigma}^{N})^{\star}(G)\rangle_{L_{\sigma}^{2}}\right|\\
    &\le \|F\|_{L_{\sigma}^{p}}\sup_{\{G:~\|G\|_{L_{\nu}^{p'}}\le1\}}\|(Q_{\sigma}^{N})^{\star}(G)\|_{L_{\sigma}^{p'}}
    \lesssim  \Biggl(\sup_{n\in\N\cup\{0\}}\frac{\sigma_{np'+1}^{\frac{1}{p'}}\nu_{np+1}^{\frac{1}{p}}}{\om_{2n+1}}\Biggr)
    ^{\frac{p'}{2}}\|F\|_{L_{\sigma}^{p}}\\
    &=D_{p}^{\frac{p'}{2}}(\om,\nu)\|F\|_{L_{\sigma}^{p}},
    \quad F\in L_{\sigma}^{p},\quad N\in\N\cup\{0\}.
    \end{split}
    \end{equation*}
Hence \eqref{sharp-eq1} is proved for each fixed $p\in(1,\infty)\setminus\{2\}$.

Finally, we show that the exponent $\frac{\max\{p,p'\}}{2}$ is optimal. For each integer $N\ge 3$, let $\nu_{N}(r)=(1-r)^{-1+\frac{1}{N}}$, and let $\om\equiv1$. We first assume $2< p<\infty$. Consider the testing functions
     $$
     f_{N}(re^{i\theta})
     =\sum_{j=1}^{N}\chi_{I_{j}}(r)e^{i2^{j}\theta},\quad 0\le r<1,\quad 0\le\theta\le 2\pi,
     $$
where $I_{j}=[1-2^{-j},1-2^{-(j+1)})$ for $j=1,\ldots,N$. Observing that $|f_{N}(re^{i\theta})|^{p}=\sum_{j=1}^{N}\chi_{I_{j}}(r)$, we have
    \begin{equation}\label{op-eq1}
    \|f_{N}\|_{L_{\nu_{N}}^{p}}^{p}
    =2\sum_{j=1}^{N}\int_{I_{j}}\nu_{N}(r)r\,dr
    \le 2\int_{0}^{1}(1-r)^{-1+\frac{1}{N}}\,dr
    =2N.
    \end{equation}
By \eqref{proof-B-P-eq9}, we obtain
    $$
    P_{0}(f_{N})(z)=2\sum_{n=0}^{\infty}(n+1)\left(\int_{0}^{1}\widehat{\left(f_{N}\right)_{s}}(n)s^{n+1}\,ds\right)z^{n},
    \quad z\in\D,
    $$
where
    $$
    \widehat{\left(f_{N}\right)_{s}}(n)=\begin{cases}
				\displaystyle \chi_{I_{j}}(s),&\quad n=2^{j},\quad j=1,\ldots,N,\\
				\displaystyle 0,
				&\quad \text{otherwise}.
				\end{cases}
    $$
Hence $P_{0}(f_{N})(z)=\sum_{j=1}^{N}e_{j} z^{2^{j}}$ with $e_{j}=2(2^{j}+1)\int_{I_{j}}s^{2^{j}+1}\,ds$. The inequality $\log(1-x)\ge -2x$, valid for all $x\in[0,\frac{1}{2}]$, gives $s^{2^{j}+1}\ge e^{-3}$ for all $s\in I_{j}$, and thus $e_{j}\ge e^{-3}$ for all $j=1,\ldots,N$. This combined with the assumption $p>2$, H\"{o}lder's inequality and Parseval's identity yields
      $$
      M_{p}^{2}(r,P_{0}(f_{N}))
      \ge  M_{2}^{2}(r,P_{0}(f_{N}))
      =\sum_{j=1}^{N}e_{j}^{2} r^{2^{j+1}}
      \ge e^{-6}\sum_{j=1}^{N}r^{2^{j+1}},
      \quad 0\le r<1,
      $$
where, by another application of $\log(1-x)\ge -2x$,
      $$
      r^{2^{j}}\ge (1-2^{-N})^{2^{j}}\ge e^{-2},\quad j=1,\ldots,N,\quad 1-2^{-N}\le r<1.
      $$
Therefore
      $$
      M_{p}(r,P_{0}(f_{N}))
      \ge e^{-5}N^{\frac{1}{2}},\quad 1-2^{-N}\le r<1.
      $$
Then it follows that
     $$
     \|P_{0}(f_{N})\|_{L_{\nu_{N}}^{p}}^{p}
     \ge 2\int_{1-2^{-N}}^{1}M^{p}_{p}(r,P_{0}(f_{N}))\nu_{N}(r)r\,dr
     \ge e^{-5p}N^{\frac{p}{2}}\int_{1-2^{-N}}^{1}\nu_{N}(r)\,dr
     =\frac{1}{2}e^{-5p}N^{\frac{p}{2}+1}.
     $$
This together with \eqref{op-eq1} shows that
      $$
      \|P_{0}\|_{L_{\nu_{N}}^{p}\to L_{\nu_{N}}^{p}}
      \ge 2^{-\frac{2}{p}}e^{-5}N^{\frac{1}{2}}.
      $$
Hence, by the estimate
      \begin{equation}\label{op-eq2}
      D_{p}(1,\nu_{N})\asymp N^{\frac{1}{p}},
      \quad N\ge 3,
      \end{equation}
where the constants in the comparison only depend on $p$, we deduce that there exists a constant $c=c(p)>0$ such that
     \begin{equation}\label{op-eq3}
     \|P_{0}\|_{L_{\nu_{N}}^{p}\to L_{\nu_{N}}^{p}}\ge cD_{p}^{\frac{p}{2}}(1,\nu_{N}).
     \end{equation}
It follows that the exponent $\frac{p}{2}$ is optimal.

We next assume $1<p<2$. Let $\eta_{N}(r)=(1-r)^{(p-1)(1-\frac{1}{N})}$ for each integer $N\ge 3$. By \eqref{op-eq3}, there exists a constant $c'=c'(p')>0$ such that
    \begin{equation*}\label{op-eq4}
    \|P_{0}\|_{L_{\eta_{N}}^{p}\to L_{\eta_{N}}^{p}}
    =\|P_{0}\|_{L_{\nu_{N}}^{p'}\to L_{\nu_{N}}^{p'}}
    \ge c'D_{p'}^{\frac{p'}{2}}(1,\nu_{N}).
    \end{equation*}
Since $D_{p}(1,\eta_{N})=D_{p'}(1,\nu_{N})\asymp N^{\frac{1}{p'}}$, the sharpness of the exponent $\frac{p'}{2}$ follows. The case $p=2$ follows immediately from \eqref{op-eq2} and the norm identity $\|P_{\om}\|_{L_{\nu}^{2}\to L_{\nu}^{2}}= D_{2}(\om,\nu)$, where the latter is a consequence of \eqref{proof-B-P-eq-p=2}, Fatou's lemma and \cite[Proposition~1]{PelRosaRat2024}. This completes the proof.
\hfill$\Box$

\section{Proof of Theorem~\ref{L-P-Reverse}}\label{S-L-P}

We begin this section with a moment characterization of the boundedness of the embedding $I: A_{\om}^{p}\to A_{\nu}^{q}$ for arbitrary radial weights $\om$ and $\nu$. The case $p=q$ will serve as a crucial tool in proving Theorem~\ref{L-P-Reverse}.

\begin{theorem}\label{Thmpq}
Let $0<q\le p<\infty$ and $\om,\nu$ be radial weights. Then $I: A_{\om}^{p}\to A_{\nu}^{q}$ is bounded if and only if
there exists a constant $C=C(\om,\nu,p,q)>0$ such that
                     \begin{equation}\label{thmpq-eq1}
                     \int_{0}^{1}\left(\sum_{n=0}^{N}a_{n}r^{2n}\right)^{\frac{q}{p}}\nu(r)r\,dr
                     \le C\left(\sum_{n=0}^{N}a_{n}\om_{2n+1}\right)^{\frac{q}{p}}
                     \end{equation}
for all $a_{0},\ldots, a_{N}\ge0$ with $N\in\N\cup\{0\}$.
Moreover,
     $$
     \|I\|_{A_{\om}^{p}\to A_{\nu}^{q}}^{q}
     \asymp \mathcal{S}_{\om,\nu,p,q}
     =\sup_{\substack{N\in\N\cup\{0\},~a_{0},\ldots,a_{N}\ge0\\
      \sum_{n=0}^{N}a_{n}>0}}
     \frac{\int_{0}^{1}\left(\sum_{n=0}^{N}a_{n}r^{2n}\right)^{\frac{q}{p}}\nu(r)r\,dr}
     {\left(\sum_{n=0}^{N}a_{n}\om_{2n+1}\right)^{\frac{q}{p}}},
     $$
where the constant of comparison depends only on $\om$, $p$ and $q$.
\end{theorem}

\begin{proof} Assume first that \eqref{thmpq-eq1} holds. Let $f\in A_{\om}^{p}\setminus\{0\}$. It follows from Hardy's convexity theorem \cite[Theorem~1.5]{Duren1970} that $\log M_{p}(r,f)$ is a convex function of $\log r$ for $0<r<1$. Then, by \cite[Theorem~1.1]{Dou2018}, there exists $F(z)=F_{f}(z)=\sum_{n=0}^{\infty}a_{n}z^{n}\in\H(\D)$ such that
  \begin{equation}\label{lemma-1-eq3}
   M^{2}_{2}(r,F)\asymp M_{p}^{p}(r,f)+1,\quad 0\le r<1.
  \end{equation}
This estimate together with Parseval's identity shows that
  \begin{equation*}\label{lemma-1-eq4}
  \sum_{n=0}^{\infty}|a_{n}|^{2}\om_{2n+1}
  =\int_{0}^{1}\left(\sum_{n=0}^{\infty}|a_{n}|^{2}r^{2n}\right)\om(r)r\,dr
  =\int_{0}^{1}M_{2}^{2}(r,F)\om(r)r\,dr
  \asymp \|f\|_{A_{\om}^{p}}^{p}+\om_{1}.
  \end{equation*}
By \eqref{thmpq-eq1} and the monotone convergence theorem, we deduce
   \begin{equation}\label{lemma-1-eq5}
   \int_{0}^{1}\left(\sum_{n=0}^{\infty}|a_{n}|^{2}r^{2n}\right)^{\frac{q}{p}}\nu(r)r\,dr
   \lesssim \left(\sum_{n=0}^{\infty}|a_{n}|^{2}\om_{2n+1}\right)^{\frac{q}{p}}<\infty.
   \end{equation}
Using H\"{o}lder's inequality for the case $p>q$, \eqref{lemma-1-eq3}, Parseval's identity and \eqref{lemma-1-eq5}, we have
  \begin{equation*}
  \begin{split}
  \|f\|_{A_{\nu}^{q}}^{q}
  &\lesssim \int_{0}^{1}\left(M_{p}^{p}(r,f)\right)^{\frac{q}{p}}\nu(r)r\,dr
  \lesssim\int_{0}^{1}\left(M_{2}^{2}(r,F)\right)^{\frac{q}{p}}\nu(r)r\,dr\\
  &=\int_{0}^{1}\left(\sum_{n=0}^{\infty}|a_{n}|^{2}r^{2n}\right)^{\frac{q}{p}}\nu(r)r\,dr
  <\infty.
  \end{split}
  \end{equation*}
Hence $A_{\om}^{p}\subset A_{\nu}^{q}$, and the boundedness of $I: A_{\om}^{p}\to A_{\nu}^{q}$ follows from the closed graph theorem.

To prove $ \|I\|^{q}_{A_{\om}^{p}\to A_{\nu}^{q}}
\lesssim \mathcal{S}_{\om,\nu,p,q}$, we first claim that there exists a constant $C=C(\om,p,q)>0$ such that $\|I\|_{A_{\om}^{p}\to A_{\tau}^{q}}^{q}\le C$ for every radial weight $\tau$ satisfying $\mathcal{S}_{\om,\tau,p,q}\le 1$. For otherwise, for every $j\in\N$, there exists a radial weight $\tau_{j}$ such that $\mathcal{S}_{\om,\tau_{j},p,q}\le 1$ and $\|I\|_{A_{\om}^{p}\to A_{\tau_{j}}^{q}}^{q}>2^{2j}$. Let $\tau=\sum_{j=1}^{\infty}2^{-j}\tau_{j}$. Observe that $\tau$ is a radial weight on $\D$, and $\mathcal{S}_{\om,\tau,p,q}\le\sum_{j=1}^{\infty}2^{-j}\mathcal{S}_{\om,\tau_{j},p,q}\le 1$.
By the boundedness argument above, $I:A_{\om}^{p}\to A_{\tau}^{q}$ is bounded. However,
     $$
     \|I\|_{A_{\om}^{p}\to A_{\tau}^{q}}^{q}
     \ge 2^{-j}\|I\|_{A_{\om}^{p}\to A_{\tau_{j}}^{q}}^{q}
     >2^{j},\quad j\in\N,
     $$
which leads to a contradiction. The desired estimate $\|I\|_{A_{\om}^{p}\to A_{\nu}^{q}}^{q}\le C\mathcal{S}_{\om,\nu,p,q}$ now follows by taking $\tau=\mathcal{S}_{\om,\nu,p,q}^{-1}\nu$.

Conversely, suppose that there is no constant $C=C(\om,p,q)$ such that $\mathcal{S}_{\om,\nu,p,q}\le C\|I\|_{A_{\om}^{p}\to A_{\nu}^{q}}^{q}$ for all radial weights $\nu$ for which $I:A_{\om}^{p}\to A_{\nu}^{q}$ is bounded. Then, for every $j\in\N$, there exist a radial weight $\nu_{j}$, a non-negative integer $N_{j}$ and non-negative numbers $a_{0}^{(j)},a_{1}^{(j)},\ldots,a_{N_{j}}^{(j)}$ such that $\|I\|_{A_{\om}^{p}\to A^{q}_{\nu_{j}}}^{q}=1$, $\sum_{n=0}^{N_{j}}a_{n}^{(j)}\om_{2n+1}=1$ and
    \begin{equation}\label{assump}
    \int_{0}^{1}\left(\sum_{n=0}^{N_{j}}a_{n}^{(j)}r^{2n}\right)^{\frac{q}{p}}\nu_{j}(r)r\,dr
    >2^{\frac{2jq}{p}}.
    \end{equation}
Let $a_{n}^{(k)}=0$ for $n>N_{k}$, and let $a_{n}=\sum_{k=1}^{\infty}2^{-k}a_{n}^{(k)}$ for $n\in\N\cup\{0\}$. Then
    \begin{equation}\label{use next}
    \sum_{n=0}^{\infty}a_{n}\om_{2n+1}=\sum_{k=1}^{\infty}2^{-k}\left(\sum_{n=0}^{N_{k}}a_{n}^{(k)}\om_{2n+1}\right)
    =\sum_{k=1}^{\infty}2^{-k}=1.
     \end{equation}
Set $S(r)=\sum_{n=0}^{\infty}a_{n}r^{2n}$ for all $0\le r<1$. Observe that \eqref{use next} yields
   $$
   S(r)\le \sum_{n=0}^{\infty}a_{n}R^{2n}
   \le\frac{1}{\widehat{\om}(R)}<\infty,
   \quad 0\le r\le R<1.
   $$
Hence $S$ is well defined and continuous on $[0,1)$. By \eqref{assump},
   \begin{equation}\label{lead contra}
   \int_{0}^{1}S(r)^{\frac{q}{p}}\nu_{j}(r)r\,dr
   \ge 2^{-\frac{jq}{p}}\int_{0}^{1}\left(\sum_{n=0}^{N_{j}}a_{n}^{(j)}r^{2n}\right)^{\frac{q}{p}}\nu_{j}(r)r\,dr
   >2^{\frac{jq}{p}},
   \quad j\in\N.
   \end{equation}
Now let
   $$
   w(r)=(S(r)+1)^{\frac{1}{p}},\quad 0\le r<1.
   $$
A direct calculation shows that $\log(S(e^{x})+1)$ is a convex function of $x$ in $(-\infty,0)$, and hence $\log w(r)$ is a convex function of $\log r$ for $0<r<1$. Moreover, $w$ is a positive, continuous and non-decreasing function on $[0,1)$. Hence, by \cite[Theorem~1.1]{Dou2018}, there exists $f\in\H(\D)$ such that
  \begin{equation}\label{lemma-1-eq1}
   M_{p}(r,f)\asymp w(r)\asymp M_{q}(r,f),\quad 0\le r<1.
  \end{equation}
The estimate \eqref{lemma-1-eq1} shows that
   $$
   \|f\|_{A_{\om}^{p}}^{p}
   \asymp \int_{0}^{1}(S(r)+1)\om(r)r\,dr
   =1+\om_{1},
   $$
which implies $f\in A_{\om}^{p}$. Moreover, by \eqref{lemma-1-eq1},
   \begin{equation*}\label{assump----------}
   \int_{0}^{1}S(r)^{\frac{q}{p}}\nu_{j}(r)r\,dr
   \le\int_{0}^{1}w(r)^{q}\nu_{j}(r)r\,dr
   \asymp \|f\|_{A_{\nu_{j}}^{q}}^{q}
   \le\|I\|_{A_{\om}^{p}\to A_{\nu_{j}}^{q}}^{q}\|f\|_{A_{\om}^{p}}^{q}
   = \|f\|_{A_{\om}^{p}}^{q},\quad j\in\N.
   \end{equation*}
This contradicts \eqref{lead contra} as $j\to\infty$.
\end{proof}

The following result is an immediate consequence of Theorem~\ref{Thmpq}. The equivalence of \rm(iii) and~\rm(iv) follows, for example, from the moment inequality $\om_{x+2}^{2}\le \om_{x}\om_{x+4}$, valid for all $x\ge1$.

\begin{corollary}\label{Corp=q}
Let $\om,\nu$ be radial weights. Then the following statements are equivalent:
           \begin{enumerate}
              \item[\rm(i)]  $I: A_{\om}^{p}\to A_{\nu}^{p}$ is bounded for some $0<p<\infty$;
              \item[\rm(ii)]  $I: A_{\om}^{p}\to A_{\nu}^{p}$ is bounded for every $0<p<\infty$;
              \item[\rm(iii)] $\sup\limits_{n\in\N\cup\{0\}}\frac{\nu_{2n+1}}{\om_{2n+1}}<\infty$;
              \item[\rm(iv)] $\sup\limits_{x\ge1}\frac{\nu_{x}}{\om_{x}}<\infty$.
	        \end{enumerate}
Moreover, for every $0<p<\infty$,
            \begin{equation*}\label{norm-1}
            \|I\|^{p}_{A_{\om}^{p}\to A_{\nu}^{p}}
            \asymp\sup_{n\in\N\cup\{0\}}\frac{\nu_{2n+1}}{\om_{2n+1}}
            \asymp\sup_{x\ge1}\frac{\nu_{x}}{\om_{x}}.
            \end{equation*}
\end{corollary}

Corollary~\ref{Corp=q} naturally leads to a candidate condition for the case $0<p<q<\infty$. We next show that this condition is sufficient for the embedding $I:A_{\om}^{p}\to A_{\nu}^{q}$ to be bounded, and is also necessary when either $\om$ or $\nu$ belongs to $\widehat{\DDD}$. However, the condition is not necessary in general, as can be seen by taking $\om(r)=(1-r)^{-2}e^{-\frac{1}{1-r}}$ and $\nu(r)=(1-r)^{\frac{2q}{p}}e^{-\frac{q}{p(1-r)}}$, where both $\om$ and $\nu$ are smooth weights but not in $\widehat{\DDD}$. This counterexample even shows that $\nu_{n}$ does not have to be dominated by $\om_{n}^{\frac{q}{p}}$ times a uniform constant when $I: A_{\om}^{p}\to A_{\nu}^{q}$ is bounded.

\begin{proposition}\label{p-less-q}
Let $0<p<q<\infty$ and $\om,\nu$ be radial weights. If
   \begin{equation}\label{conj-eq1}
   \sup_{n\in\N}\frac{\nu_{n}}{\om_{n}^{\frac{q}{p}}(n+1)^{1-\frac{q}{p}}}<\infty,
   \end{equation}
then $I: A_{\om}^{p}\to A_{\nu}^{q}$ is bounded. Moreover, if either $\om$ or $\nu$ belongs to $\widehat{\DDD}$, then \eqref{conj-eq1} is also a necessary condition for $I: A_{\om}^{p}\to A_{\nu}^{q}$ to be bounded.
\end{proposition}

\begin{proof} Assume first \eqref{conj-eq1}. Let $f\in A_{\om}^{p}\setminus\{0\}$. Following the argument at the beginning of the proof of Theorem~\ref{Thmpq}, namely, by applying Hardy's convexity theorem, \cite[Theorem~1.1]{Dou2018} and  Parseval's identity,
we find $F(z)=F_{f}(z)=\sum_{n=0}^{\infty}a_{n}z^{n}\in\H(\D)$ such that
  \begin{equation}\label{proposition-eq1}
  M_{q}^{q}(r,f)+1
  \asymp M^{2}_{2}(r,F)
  =\sum_{n=0}^{\infty}|a_{n}|^{2}r^{2n},\quad 0\le r<1.
  \end{equation}
It follows from \cite{Duren1969} that the embedding $I: H^{p}\to A_{\frac{q}{p}-2}^{q}$ is bounded, where $H^{p}$ denotes the Hardy space of functions $h\in\mathcal{H}(\D)$ for which $\|h\|_{H^{p}}=\lim_{s\to 1^-} M_{p}(s,h)<\infty$. For each fixed $0\le r<1$, $f_{r^{\frac{q}{p}}}\in H^{p}$ with $\|f_{r^{\frac{q}{p}}}\|_{H^{p}}=M_{p}(r^{\frac{q}{p}},f)$. This together with the non-decreasing property of $M_{p}(r,f)$ with respect to $r\in[0,1)$ yields
    \begin{equation}\label{embed}
    \int_{0}^{1}M_{q}^{q}(s,f_{r^{\frac{q}{p}}})(1-s)^{\frac{q}{p}-2}s\,ds
    \lesssim\|I\|_{H^{p}\to A_{\frac{q}{p}-2}^{q}}^{q}M_{p}^{q}(r^{\frac{q}{p}},f)
    \lesssim M_{p}^{q}(r,f),
    \quad 0\le r<1.
    \end{equation}
By \eqref{proposition-eq1}, \eqref{conj-eq1}, Minkowski's inequality, another application of \eqref{proposition-eq1} and using \eqref{embed}, we have
\begin{equation*}
\begin{split}
\|f\|_{A_{\nu}^{q}}^{p}
&
\lesssim\left(\int_{0}^{1}\left(\sum_{n=0}^{\infty}|a_{n}|^{2}s^{2n}\right)\nu(s)s\,ds\right)^{\frac{p}{q}}
=\left(\sum_{n=0}^{\infty}|a_{n}|^{2}\nu_{2n+1}\right)^{\frac{p}{q}}\\
&\lesssim\left(\sum_{n=0}^{\infty}|a_{n}|^{2}\left(\int_{0}^{1}s^{2n+1}(1-s)^{\frac{q}{p}-2}\,ds\right)
\om_{2n+1}^{\frac{q}{p}}\right)^{\frac{p}{q}}\\
&\le\int_{0}^{1}\left(\sum_{n=0}^{\infty}|a_{n}|^{2}\left(\int_{0}^{1}s^{2n+1}(1-s)^{\frac{q}{p}-2}\,ds\right)
r^{\frac{2nq}{p}}\right)^{\frac{p}{q}}\om(r)r\,dr\\
&=\int_{0}^{1}\left(\int_{0}^{1}\left(\sum_{n=0}^{\infty}|a_{n}|^{2}\left(r^{\frac{q}{p}}s\right)^{2n}\right)
(1-s)^{\frac{q}{p}-2}s\,ds\right)^{\frac{p}{q}}\om(r)r\,dr\\
& \asymp\int_{0}^{1}\left(\int_{0}^{1}\left(M_{q}^{q}(r^{\frac{q}{p}}s,f)+1\right)
(1-s)^{\frac{q}{p}-2}s\,ds\right)^{\frac{p}{q}}\om(r)r\,dr
\lesssim\|f\|_{A_{\om}^{p}}^{p}+\om_{1}.
\end{split}
\end{equation*}
Hence $A_{\om}^{p}\subset A_{\nu}^{q}$, and the closed graph theorem shows that $I: A_{\om}^{p}\to A_{\nu}^{q}$ is bounded.

Next we assume first that $\om\in\widehat{\DDD}$ and that $\nu$ is a radial weight. By \cite[Theorem~1]{PR2015/2}, $I: A_{\om}^{p}\to A_{\nu}^{q}$ is bounded if and only if
    \begin{equation}\label{conj-eq2}
    \sup_{0\le r<1}\frac{\widehat{\nu}(r)}{\widehat{\om}(r)^{\frac{q}{p}}(1-r)^{\frac{q}{p}-1}}<\infty.
    \end{equation}
Observe that \eqref{conj-eq1} implies \eqref{conj-eq2}, since the estimates $\om_{x}\asymp \widehat{\om}(1-\frac{1}{x})$ and $\widehat{\nu}(1-\frac{1}{x})\lesssim\nu_{x}$ hold for all $x\in[1,\infty)$. The converse implication follows from the estimate
     $$
     \widehat{\om}(r)\lesssim\left(\frac{1-r}{1-t}\right)^{\beta}\widehat{\om}(t),
     \quad 0\le r\le t<1,
     $$
for some $\beta=\beta(\om)>0$ \cite[Lemma~2.1]{PelSum14}.

We now consider the case where $\nu\in\widehat{\DDD}$ and $\om$ is an arbitrary radial weight. For each $n\in\N$, let $m=\lceil \frac{n}{p}\rceil$. Then we have
    \begin{equation}\label{change-weights}
    \|z^{m}f\|_{A_{\nu}^{q}}
    \lesssim \|z^{m}f\|_{A_{\om}^{p}}
    \le2^{\frac{1}{p}}\om_{pm+1}^{\frac{1}{p}}\|f\|_{H^{p}}
    \le2^{\frac{1}{p}}\om_{n}^{\frac{1}{p}}\|f\|_{H^{p}},
    \quad f\in H^{p}.
    \end{equation}
Let
   $$
   S(z)=\left\{r e^{i \theta}: |z|\leq r<1,|\arg z-\theta|\le \frac{1-|z|}{2}\right\},\quad z\in\D\setminus\{0\},
   $$
be the Carleson square associated with $z$ and let $S(0)=\D$. Further, let $d\nu_{m,q}=|\cdot|^{mq}\nu\,dA$. By \eqref{change-weights} and \cite{Duren1969}, we deduce
   \begin{equation}\label{change-weights-2}
   \sup_{z\in\D}\frac{\nu_{m,q}(S(z))}{(1-|z|)^{\frac{q}{p}}}
   \lesssim \om_{n}^{\frac{q}{p}},\quad n\in\N.
   \end{equation}
Choose $z\in\D$ such that $|z|=1-\frac{1}{n+1}$. Then the hypothesis $\nu\in\widehat{\DDD}$ and \eqref{change-weights-2} yield
  $$
  \frac{\nu_{n}}{\om_{n}^{\frac{q}{p}}(n+1)^{1-\frac{q}{p}}}
  \asymp\frac{\widehat{\nu}(z)}{\om_{n}^{\frac{q}{p}}(1-|z|)^{\frac{q}{p}-1}}
  \asymp \frac{\nu_{m,q}(S(z))}{\om_{n}^{\frac{q}{p}}(1-|z|)^{\frac{q}{p}}}
  \lesssim 1,\quad n\in\N,
  $$
which finishes the proof.
\end{proof}

One may naturally wonder whether the characterization \eqref{thmpq-eq1} given in Theorem~\ref{Thmpq} is consistent with those in \cite[Theorem~1]{PR2015/2} for the embedding $I: A_{\om}^{p}\to L_{\mu}^{q}$ when $\om\in\widehat{\DDD}$ and $d\mu=\nu\,dA$, with $\nu$ being a radial weight, since the corresponding conditions look \mbox{different}. As shown above, the equivalence of the characterizations is straightforward in the case $0<p=q<\infty$. We now consider the case $q<p$. We first recall the notation related to cones and tents. The non-tangential approach region is defined by
    $$
    \Gamma(\z)=\left\{z\in\D:|\arg z-\arg\z|<\frac{1}{2}\left(1-\left|\frac{z}{\z}\right|\right)\right\},
    \quad \z\in\D\setminus\{0\},
    $$
and the Carleson tent is $T(z)=\{\z\in\D:z\in\Gamma(\z)\}$ for all $z\in\D\setminus\{0\}$. Let
    $$
    B_{\nu,\om}(\z)=\int_{\Gamma(\z)}\frac{\nu(z)}{\om(T(z))}\,dA(z),\quad \z\in\D\setminus\{0\}.
    $$
First we assume $B_{\nu,\om}\in L_{\om}^{\frac{p}{p-q}}$. Let
    $$
    S_{N}(r)=\sum_{n=0}^{N}a_{n}r^{2n}, \quad 0\le r<1,\quad N\in\N, \quad a_{0},\ldots,a_{N}\ge0.
    $$
By Fubini's theorem and H\"{o}lder's inequality, we have
    \begin{equation*}\label{observe-eq1}
    \begin{split}
    &\int_{0}^{1}S_{N}(r)^{\frac{q}{p}}\nu(r)r\,dr
    \le\int_{0}^{1}\left(\frac{1}{\int_{r}^{1}\left(1-\frac{r}{s}\right)\om(s)s\,ds}
    \int_{r}^{1}S_{N}(t)^{\frac{q}{p}}\left(1-\frac{r}{t}\right)\om(t)t\,dt\right)\nu(r)r\,dr\\
    &\quad=\int_{0}^{1}\left(\int_{0}^{t}\frac{\left(1-\frac{r}{t}\right)}
    {\int_{r}^{1}\left(1-\frac{r}{s}\right)\om(s)s\,ds}\nu(r)r\,dr\right)S_{N}(t)^{\frac{q}{p}}\om(t)t\,dt
    =\int_{0}^{1}B_{\nu,\om}(t)S_{N}(t)^{\frac{q}{p}}\om(t)t\,dt\\
    &\quad\le\left(\int_{0}^{1}B_{\nu,\om}(t)^{\frac{p}{p-q}}\om(t)t\,dt\right)^{\frac{p-q}{p}}
    \left(\int_{0}^{1}S_{N}(t)\om(t)t\,dt\right)^{\frac{q}{p}}
    \asymp\|B_{\nu,\om}\|_{L_{\om}^{\frac{p}{p-q}}}\left(\int_{0}^{1}S_{N}(t)\om(t)t\,dt\right)^{\frac{q}{p}},
    \end{split}
    \end{equation*}
which yields \eqref{thmpq-eq1}. Conversely, by the hypothesis $\om\in\widehat{\DDD}$, it follows that
    \begin{equation*}\label{observe-eq2}
    B_{\nu,\om}(\z)
    \le\int_{0}^{|\z|}\frac{1-s}
    {\int_{\frac{1+s}{2}}^{1}\left(1-\frac{s}{r}\right)\om(r)r\,dr}\nu(s)s\,ds
    \lesssim\int_{0}^{|\z|}\frac{\nu(s)s}
    {\widehat{\om}(s)}\,ds,\quad \z\in\D\setminus\{0\}.
    \end{equation*}
Therefore it remains to show that
     \begin{equation}\label{observe-eq3}
     \int_{0}^{1}\left(\int_{0}^{r}\frac{\nu(s)}{\widehat{\om}(s)}s\,ds\right)^{\frac{p}{p-q}}\om(r)r\,dr<\infty.
     \end{equation}
Let $U(r)=U_{\nu,\om}(r)=\int_{0}^{r}\frac{\nu(s)}{\widehat{\om}(s)}s\,ds$ for $0\le r<1$. Set $b_{0}=0$ and $b_{n}=1-\frac{1}{2n}$ for all $n\in\N$. For each $N\in\N$, define $M_{N}(r)=U(\min\{r,b_{N+1}\})^{\frac{p}{p-q}}$ for $0\le r<1$. Observe that $M_{N}$ is non-decreasing and absolutely continuous on $[0,1)$, with $M_{N}(0)=0$ and $M_{N}'\equiv0$ on $(b_{N+1},1)$. We now let $S_{N}(r)=\sum_{n=0}^{N}(M_{N}(b_{n+1})-M_{N}(b_{n}))r^{2n}$ for $0\le r<1$. Using the hypothesis $\om\in\widehat{\DDD}$ and Fubini's theorem, we have
    \begin{equation}\label{observe-eq6}
    \begin{split}
    \int_{0}^{1}S_{N}(r)\om(r)r\,dr
    &=\sum_{n=0}^{N}\left(M_{N}(b_{n+1})-M_{N}(b_{n})\right)\om_{2n+1}\\
    &\lesssim \sum_{n=0}^{N}\left(\int_{b_{n}}^{b_{n+1}}M_{N}'(t)\,dt\right)\widehat{\om}(b_{n+1})
    \le\int_{0}^{1}M_{N}'(t)\widehat{\om}(t)\,dt\\
    &=\int_{0}^{1}\left(\int_{0}^{r}M_{N}'(t)\,dt\right)\om(r)r\,dr
    =\int_{0}^{1}M_{N}(r)\om(r)r\,dr,\quad N\in\N.
    \end{split}
    \end{equation}
For every $r\in[0,b_{N+1})$, let $j\in[0,N]$ be the integer such that $b_{j}\le r<b_{j+1}$. Since $r^{2j}\ge b_{j}^{2j}\ge \frac{1}{4}$ for $j\in\N$, we obtain
    $$
    S_{N}(r)\ge r^{2j}\sum_{n=0}^{j}\left(M_{N}(b_{n+1})-M_{N}(b_{n})\right)
    \ge\frac{1}{4}M_{N}(b_{j+1})\ge\frac{1}{4}M_{N}(r)
    =\frac{1}{4}U(r)^{\frac{p}{p-q}},\quad 0\le r<b_{N+1}.
    $$
This combined with Fubini's theorem, \eqref{thmpq-eq1} and \eqref{observe-eq6} shows that
    \begin{equation*}\label{observe-eq7}
    \begin{split}
    &\int_{0}^{1}M_{N}(r)\om(r)r\,dr
    =\int_{0}^{b_{N+1}}M_{N}'(t)\widehat{\om}(t)\,dt
    =\frac{p}{p-q}\int_{0}^{b_{N+1}}U(t)^{\frac{q}{p-q}}\nu(t)t\,dt\\
    &\quad\le\frac{4^{\frac{q}{p}}p}{p-q}\int_{0}^{b_{N+1}}S_{N}(t)^{\frac{q}{p}}\nu(t)t\,dt
    \lesssim \left(\int_{0}^{1}S_{N}(t)\om(t)t\,dt\right)^{\frac{q}{p}}
    \lesssim \left(\int_{0}^{1}M_{N}(r)\om(r)r\,dr\right)^{\frac{q}{p}},\quad N\in\N.
    \end{split}
    \end{equation*}
As $M_{N}$ is bounded for each fixed $N\in\N$, we deduce
     $$
     \int_{0}^{1}M_{N}(r)\om(r)r\,dr\lesssim1,\quad N\in\N.
     $$
Finally $M_{N}(r)$ tends to $U(r)^{\frac{p}{p-q}}$ as $N\to\infty$ for each $r\in[0,1)$, and hence Fatou's lemma yields \eqref{observe-eq3}.

\medskip

We now prove Theorem~\ref{L-P-Reverse} with the aid of Corollary~\ref{Corp=q}.

\medskip

\noindent\emph{Proof of Theorem~\ref{L-P-Reverse}}. As mentioned in \cite{PelRat2021}, it suffices to consider the case $k=1$ since $\om\in\mathcal{M}$ implies $\om_{[\beta]}\in\mathcal{M}$ for each $\beta>0$. By the proof of \cite[Theorem~5]{PelRat2021}, it follows that $\om\in\mathcal{M}$ is a necessary condition for \eqref{L-P-Reverse-eq1} to hold. We now prove sufficiency.

We first let $0<p\le 2$. An application of the well-known continuous embedding $\mathcal{D}_{p-1}^{p}\subseteq H^{p}$, where $\mathcal{D}_{p-1}^{p}=\{h\in\mathcal{H}(\D):\|h\|_{\mathcal{D}_{p-1}^{p}}=\|h'\|_{A_{p-1}^{p}}+|h(0)|<\infty\}$, (see \cite[p.~837]{BaeGirPel2004} or \cite[Lemma~1.4]{Vin1995}) to the dilated function $f_{r}$, together with Fubini's theorem, shows that
    \begin{equation}\label{L-P-Reverse-eq2}
    \begin{split}
    \|f\|_{A_{\om}^{p}}^{p}
    &\lesssim\int_{0}^{1}r^{p+1}\left(\int_{0}^{1}\left(\int_{0}^{2\pi}|f'(rse^{i\theta})|^{p}\,d\theta\right)(1-s)^{p-1}s\,ds\right)
    \om(r)\,dr+|f(0)|^{p}\\
    &=2\pi\int_{0}^{1}\left(\int_{0}^{r}M_{p}^{p}(s,f')(r-s)^{p-1}s\,ds\right)\om(r)\,dr+|f(0)|^{p}\\
    &=2\pi\int_{0}^{1}M_{p}^{p}(s,f')W(s)s\,ds+|f(0)|^{p},\quad f\in\H(\D),
    \end{split}
    \end{equation}
where
    $$
    W(s)=W_{\om,p}(s)=\int_{s}^{1}(r-s)^{p-1}\om(r)\,dr,\quad 0\le s<1.
    $$
By Fubini's theorem and \eqref{property-M}, we obtain
    \begin{equation*}
    \begin{split}
    W_{x}
    &=\int_{0}^{1}\left(\int_{0}^{r}(r-s)^{p-1}s^{x}\,ds\right)\om(r)\,dr
    =\left(\int_{0}^{1}(1-t)^{p-1}t^{x}\,dt\right)\om_{x+p}\\
    &\le\left(\int_{0}^{1}(1-t)^{p-1}t^{x}\,dt\right)\om_{x}
    \lesssim\left(\sup_{y\ge1}\left(\int_{0}^{1}(1-t)^{p-1}t^{y}\,dt\right)y^{p}\right)\cdot\left(\om_{[p]}\right)_{x}
    \lesssim\left(\om_{[p]}\right)_{x},\quad x\ge1.
    \end{split}
    \end{equation*}
This combined with \eqref{L-P-Reverse-eq2} and Corollary~\ref{Corp=q} implies
    $$
    \|f\|_{A_{\om}^{p}}^{p}
    \lesssim\|f'\|_{A_{W}^{p}}^{p}+|f(0)|^{p}
    \lesssim \|f'\|_{A_{\om_{[p]}}^{p}}^{p}+|f(0)|^{p},\quad f\in\H(\D),
    $$
which proves \eqref{L-P-Reverse-eq1} for the case $k=1$.

Next we let $2<p<\infty$. Assume first that $f\in H^{\infty}$, the space of all bounded analytic functions on $\D$. Take an integer $n=n(p)\ge 2$ such that $\frac{p}{n}\le 2$. Then by applying \eqref{L-P-Reverse-eq1} to $f^{n}$ and $\frac{p}{n}$, there exists a constant $C=C(\om,p)>0$ such that
  \begin{equation}\label{L-P-Reverse-eq3}
  \|f\|_{A_{\om}^{p}}^{p}
  =\|f^{n}\|_{A_{\om}^{\frac{p}{n}}}^{\frac{p}{n}}
  \le C\|(f^{n})'\|_{A_{\om_{[\frac{p}{n}]}}^{\frac{p}{n}}}^{\frac{p}{n}}
  +C|f(0)|^{p},
  \quad f\in H^{\infty}.
  \end{equation}
By H\"{o}lder's inequality, we get
  \begin{equation*}\label{L-P-Reverse-eq4}
  \|(f^{n})'\|_{A_{\om_{[\frac{p}{n}]}}^{\frac{p}{n}}}^{\frac{p}{n}}
  =n^{\frac{p}{n}}\int_{\D}|f|^{\frac{p(n-1)}{n}}|f'|^{\frac{p}{n}}\om_{[\frac{p}{n}]}\,dA
  \le n^{\frac{p}{n}}\|f\|_{A_{\om}^{p}}^{\frac{p(n-1)}{n}}\|f'\|_{A_{\om_{[p]}}^{p}}^{\frac{p}{n}},
  \quad f\in H^{\infty}.
  \end{equation*}
This together with \eqref{L-P-Reverse-eq3} yields
    \begin{equation*}
    \|f\|_{A_{\om}^{p}}^{p}
    \le Cn^{\frac{p}{n}}\|f\|_{A_{\om}^{p}}^{\frac{p(n-1)}{n}}\|f'\|_{A_{\om_{[p]}}^{p}}^{\frac{p}{n}}
    +C|f(0)|^{p},
    \quad f\in H^{\infty},
    \end{equation*}
and hence \eqref{L-P-Reverse-eq1} holds for all $f\in H^{\infty}$. Now we consider $f\in\H(\D)$. The non-decreasing property of $M_{p}^{p}(r,f')$ with respect to $r\in[0,1)$ shows that
    $$
    \|f_{r}\|_{A_{\om}^{p}}^{p}
    \lesssim \|(f_{r})'\|_{A_{\om_{[p]}}^{p}}^{p}+|f(0)|^{p}
    \le \|f'\|_{A_{\om_{[p]}}^{p}}^{p}+|f(0)|^{p},\quad f\in\H(\D).
    $$
Then Fatou's lemma gives \eqref{L-P-Reverse-eq1} for all $f\in\H(\D)$, which completes the proof. \hfill$\Box$

\subsection*{AI declaration:}\label{AI}

ChatGPT (OpenAI) was used to explore proofs of the main results and to assist in refining the mathematical arguments. The authors carefully examined and thoroughly verified every step of the derivations based on their own mathematical understanding, reorganized the overall proof structure and conducted the related studies. The authors wrote the entire manuscript based on their own domain expertise, with limited assistance from ChatGPT to improve the wording and clarity of selected sentences (as illustrated by the wording of this declaration, which was formulated with AI assistance based on information provided by the authors). The authors take full responsibility for all aspects of this manuscript.

\bibliographystyle{amsplain}

\begin{thebibliography}{00}

\bibitem{AbaDou2012}    E.~Abakumov and E.~Doubtsov,
                        Reverse estimates in growth spaces,
					    Math. Z. 271 (2012), no. 1-2, 399--413.

\bibitem{AbaDou2015}    E.~Abakumov and E.~Doubtsov,
                        Moduli of holomorphic functions and logarithmically convex radial weights,
					    Bull. Lond. Math. Soc. 47 (2015), no. 3, 519--532.

\bibitem{AC}
                        A.~Aleman and O.~Constantin,
                        Spectra of integration operators on weighted Bergman spaces,
                        J. Anal. Math. 109 (2009), 199--231.


\bibitem{APR1}
                        A.~Aleman, S.~Pott and M.~C.~Reguera,
                        Sarason conjecture on the Bergman space,
                        Int. Math. Res. Not. (2017), no. 14, 4320--4349.




\bibitem{BaeGirPel2004}   A.~Baernstein II, D.~Girela and J.~\'{A}.~Pel\'aez,
                          Univalent functions, Hardy spaces and spaces of Dirichlet type,
					      Illinois J. Math. 48 (2004), no. 3, 837--859.


\bibitem{Be}      D.~Bekoll\'{e},
                  In\'{e}galit\'{e} \`a poids pour le projecteur de Bergman dans la boule unit\'{e} de ${\bf C}^{n}$,
                  Studia Math. 71 (1981/82), no. 3, 305--323.

\bibitem{BB}       D.~Bekoll\'{e} and A.~Bonami,
                   In\'{e}galit\'{e}s \`a poids pour le noyau de Bergman,
                   C. R. Acad. Sci. Paris S\'{e}r. A-B 286 (1978), no. 18, A775--A778.



\bibitem{Car2026}       A.~Carbery,
                         Littlewood, Paley and almost-orthogonality: a theory well ahead of its time,
                          J. London Math. Soc. (2) 113 (2026), no. 5, Paper No. e70528, 25 pp.




\bibitem{Dos2004}       M.~Dostani\'{c},
                         Unboundedness of the Bergman projections on $L^{p}$ spaces with exponential weights,
                       Proc. Edinb. Math. Soc. (2) 47 (2004), no. 1, 111--117.
					
\bibitem{Dos2009}       M.~Dostani\'{c},
                         Boundedness of the Bergman projections on $L^{p}$ spaces with radial weights,
                         Publ. Inst. Math. (Beograd) (N.S.) 86 (2009), 5--20.

\bibitem{Dou2018}       E.~Doubtsov,
                        Integral means of holomorphic functions as generic log-convex weights,
					    Bull. Aust. Math. Soc. 97 (2018), no. 1, 88--93.

\bibitem{DHWW}      	Y.~Duan, J.~Hong, S.~Wang and Z.~Wang,
						Localization and weighted theory on the Bergman spaces,
                        \url{https://arxiv.org/pdf/2609.27713.pdf}.



\bibitem{Duren1969}    P.~L.~Duren,
					   Extension of a theorem of Carleson,
					   Bull. Amer. Math. Soc. 75 (1969), 143--146.

\bibitem{Duren1970}    P.~L.~Duren,
					   Theory of $H^p$ Spaces,
					   Pure and Applied Mathematics, vol. 38, Academic Press, New York-London, 1970.


\bibitem{EG1977}       R.~E.~Edwards and G.~I.~Gaudry,
                       Littlewood-Paley and Multiplier Theory,
                       Ergebnisse der Mathematik und ihrer Grenzgebiete [Results in Mathematics and Related Areas], vol. 90, Springer-Verlag, Berlin-New York, 1977.





\bibitem{GroPelRat2014}      J.~Gr\"{o}hn, J.~\'{A}.~Pel\'aez and J.~R\"atty\"a,
                     Jointly maximal products in weighted growth spaces,
                     Ann. Acad. Sci. Fenn. Math. 39 (2014), no. 1, 109--118.



\bibitem{Hoff1988}
               K.~Hoffman,
               Banach Spaces of Analytic Functions, Reprint of the 1962 original,
               Dover Publications, Inc., New York, 1988.



\bibitem{KP2006}       S.~V.~Kislyakov and D.~V.~Parilov,
                       On the Littlewood-Paley theorem for arbitrary intervals,
                       Zap. Nauchn. Sem. S.-Peterburg. Otdel. Mat. Inst. Steklov. (POMI) 327 (2005), Issled. po Line\u{\i}n. Oper. i Teor. Funkts. 33, 98--114, 236--237; translation in J. Math. Sci. (New York) 139 (2006), no. 2, 6417--6424.

\bibitem{KwonPav2011}      E.~G.~Kwon and M.~Pavlovi\'{c},
                 BiBloch mappings and composition operators from Bloch type spaces to BMOA,
                  J. Math. Anal. Appl. 382 (2011), no. 1, 303--313.


\bibitem{LW}      	Y.~Li and Z.~Wang,
						Strong and weak-type estimates for radial weighted Bergman projections,
                        \url{https://arxiv.org/pdf/2607.10742.pdf}.



\bibitem{LP1931}       J.~E.~Littlewood and R.~E.~A.~C.~Paley,
                       Theorems on Fourier series and power series,
                       J. London Math. Soc.~6 (1931), no. 3, 230--233.



\bibitem{LP1936}       J.~E.~Littlewood and R.~E.~A.~C.~Paley,
                       Theorems on Fourier series and power series (II),
                       Proc. London Math. Soc. (2) 42 (1936), no. 1, 52--89.












\bibitem{MOPR2023}      F.~J.~Mart\'{\i}n-Reyes, P.~Ortega, J.~\'{A}.~Pel\'aez and J.~R\"atty\"a,
                        One weight inequality for Bergman projection and Calder\'{o}n operator induced by radial weight,
					    Proc. Amer. Math. Soc. 151 (2023), no. 12, 5189--5203.





\bibitem{PelSum14}      J.~\'{A}.~Pel\'aez,
                        Small weighted Bergman spaces,
                        Proceedings of the Summer School in Complex and Harmonic Analysis, and Related Topics, 29--98,
                        Publ. Univ. East. Finl. Rep. Stud. For. Nat. Sci., 22, Univ. East. Finl., Fac. Sci. For., Joensuu, 2016.

\bibitem{PelRosaRat2024}    J.~\'{A}.~Pel\'aez, E.~de~la~Rosa and J.~R\"atty\"a,
                        Bergman projection on Lebesgue space induced by doubling weight,
					    Results Math. 79 (2024), no. 1, Paper No. 27, 19 pp.

\bibitem{PR2015/2}      J.~\'{A}.~Pel\'aez and J.~R\"atty\"a,
                        Embedding theorems for Bergman spaces via harmonic analysis,
                        Math. Ann. 362 (2015), no. 1-2, 205--239.

\bibitem{PR2016/1}      J.~\'{A}.~Pel\'aez and J.~R\"atty\"a,
                        Two weight inequality for Bergman projection,
                        J. Math. Pures Appl. (9) 105 (2016), no. 1, 102--130.

\bibitem{PelRat2021}    J.~\'{A}.~Pel\'aez and J.~R\"atty\"a,
                        Bergman projection induced by radial weight,
					    Adv. Math. 391 (2021), Paper No. 107950, 70 pp.



\bibitem{PRW}
                     J.~\'{A}.~Pel\'aez, J.~R\"atty\"a and B.~D.~Wick,
                     Bergman projection induced by kernel with integral representation,
                      J. Anal. Math. 138 (2019), no. 1, 325--360.

\bibitem{PRWW}      	A.~Pennanen, J.~R\"atty\"a, S.~Wang and F.~Wu,
						Optimal off-diagonal upper estimates for Bergman reproducing kernels,
                        \url{https://arxiv.org/pdf/2607.19959.pdf}.

\bibitem{RU1991}        W.~Ramey and D.~Ullrich,
                        Bounded mean oscillation of Bloch pull-backs,
					    Math. Ann. 291 (1991), no. 4, 591--606.



\bibitem{Rubio1985}       J.~L.~Rubio de Francia,
                       A Littlewood-Paley inequality for arbitrary intervals,
                       Rev. Mat. Iberoamericana 1 (1985), no. 2, 1--14.


\bibitem{Vin1995}       S.~A.~Vinogradov,
                        Multiplication and division in the space of analytic functions with an area-integrable derivative, and in some related spaces,
					    Zap. Nauchn. Sem. S.-Peterburg. Otdel. Mat. Inst. Steklov. (POMI) 222 (1995), Issled. po Line\u{\i}n. Oper. i Teor. Funktsi\u{\i}. 23, 45--77, 308; translation in J. Math. Sci. (New York) 87 (1997), no. 5, 3806--3827.		

\bibitem{zhu2007}      K.~Zhu,
                       Operator Theory in Function Spaces, second ed., Mathematical Surveys and Monographs, vol. 138,
                       American Mathematical Society, Providence, RI, 2007.

\end{thebibliography}

\end{document}